\documentclass[a4paper,12pt,twoside]{article}
\usepackage{wiaspreprint}

\usepackage{amsmath,amssymb,amsthm,mathtools,enumitem}
\usepackage{xcolor}
\usepackage{graphicx}
\newtheorem{lemma}{Lemma}[section]
\newtheorem{theorem}[lemma]{Theorem}
\newtheorem{proposition}[lemma]{Proposition}

\newtheorem{remark}[lemma]{Remark}
\newcommand{\Om}{\Omega}\newcommand{\dd}{\,\mathrm d}\newcommand{\R}{\mathbb R}
\newcommand{\norm}[1]{\left\lVert#1\right\rVert}
\newcommand{\dual}[2]{\langle #1,#2\rangle}
\newcommand{\dfalpha}{f_\alpha(\alpha,\theta)}
\newcommand{\dftheta}{f_\theta(\alpha,\theta)}
\newcounter{assumption}

\newcommand{\assitem}[1]{%
  \item[\textbf{(A\number\numexpr\value{assumption}+1\relax) #1}]%
  \refstepcounter{assumption}}
\newcommand{\assref}[1]{\textup{(\ref{#1})}}

\usepackage{microtype}
\usepackage{caption}
\usepackage{subcaption}
\usepackage{float}
\usepackage{color}
\usepackage{hyperref}
\hypersetup{
    colorlinks=true,
    linkcolor=blue,
    citecolor=red
    }
\makeatletter
\newcommand{\wias@nofn}[1]{}
\newcommand{\coverfnmark}[1]{\ifx\footnote\wias@nofn\else#1\fi}
\makeatother

\begin{document}
\author[A.\,A.~Arara, J.~Breuer, D.~H\"omberg, A.~Kv\ae rn\o, L.~Plato]{%
Alemayehu Adugna Arara\footnote{Department of Mathematics \\
Hawassa University \\ P.O.Box 05 \\ Hawassa \\ Ethiopia\\
E-Mail: alemayehuadugna@hu.edu.et}%
, Jamey Breuer\footnote{Weierstrass Institute \\
Anton-Wilhelm-Amo-Str. 39 \\ 10117 Berlin \\ Germany \\
E-Mail: jamey.breuer@wias-berlin.de\\
\phantom{E-Mail:} dietmar.homberg@wias-berlin.de\\
\phantom{E-Mail:} luisa.plato@wias-berlin.de	
}%
, Dietmar H\"omberg\coverfnmark{\footnotemark[2]\textsuperscript{,}}\footnote{Institut f\"ur Mathematik \\
Technische Universit\"at Berlin \\ Stra\ss{}e des 17.~Juni 136 \\ 10623 Berlin \\ Germany}%
, Anne Kv\ae rn\o\footnote{Department of Mathematical Sciences \\
Norwegian University of Science and Technology (NTNU) \\
7491 Trondheim \\ Norway\\
E-Mail: anne.kvarno@ntnu.no}%
, Luisa Plato\coverfnmark{\footnotemark[2]}%
}
\title[Time-optimal control of a rubber curing model]{Time-optimal control of a rubber curing model}	
\nopreprint{3334}	
\selectlanguage{english}		
\date{December 16, 2026}			
\thanks{This work was partially supported by a grant from the IMU-CDC and the Simons
Foundation.}				
\maketitle
\begin{abstract}We investigate a time-optimal control problem for rubber vulcanization, modeled by a strongly coupled system consisting of a parabolic heat equation and a nonlinear kinetic equation for the degree of cure. The cure-dependent thermal conductivity and the exothermic reaction couple the two state variables, while the heat-transfer coefficient in a Robin condition on the bladder boundary serves as a time-dependent control, representing changes in effective thermal exchange associated with bladder pressure. The final curing time is optimized simultaneously with this boundary control. After transforming the free-time problem to a fixed time interval, we analyze existence, uniqueness, regularity, and stability of the coupled state system. We then study existence of optimal controls, differentiability of the control-to-state map, and adjoint-based first-order necessary optimality conditions. The numerical framework combines finite element discretization with automatically generated adjoint gradients and Python-based optimization.
\end{abstract}
\section{Introduction}\label{sec:introduction}
Vulcanization is a decisive step in tire manufacturing: during curing, the shaped rubber compound is heated under pressure, and chemical crosslinks form between polymer chains. The resulting network determines important properties of the finished tire, including elasticity, strength, wear resistance, and dimensional stability. Because a tire contains regions of different thickness and thermal response, the temperature and degree of cure generally evolve nonuniformly. A curing cycle must therefore deliver sufficiently uniform vulcanization throughout the material without unnecessarily prolonged heating.

A common phenomenological description couples transient heat conduction to a kinetic evolution law for the local degree of cure. 
In such laws, the curing rate is usually written as the product of two factors. The first depends only on temperature and is typically of Arrhenius type, that is, it increases very rapidly with temperature, so that even moderate heating accelerates the reaction considerably. The second depends only on the current degree of cure and describes how the rate changes as the reaction proceeds, vanishing once the material is fully cured.
The exothermic reaction contributes a source term to the heat balance,
while the evolving cure state may affect the thermal conductivity. 
Such coupled heat-transfer and curing models have been employed in numerical investigations of rubber vulcanization, 
including simulations of tire-related components and the optimization of process parameters; 
see, for example, \cite{Lubura2023}. 
Experimental investigations of thermal conductivity as a function of the state of cure provide motivation for incorporating this coupling into the diffusion coefficient \cite{Cheheb2012}. 
Phenomenological studies of the vulcanization of SBR/BR compounds, that is, blends of the two synthetic rubbers styrene--butadiene rubber (SBR) and butadiene rubber (BR) widely used in tires, also illustrate the sensitivity of kinetic parameters to compound composition \cite{SBRBR2023}. The present work uses a parabolic heat equation coupled to a pointwise ordinary differential equation for the degree of cure, with an Arrhenius-type reaction factor and a conductivity depending on the cure state.

In industrial tire curing, the bladder is pressurized to press the uncured tire against the heated mold and to promote heat transfer at the inner surface. Changes in bladder pressure can alter the mechanical contact and thus the effective thermal exchange, although the relationship also depends on the bladder material, geometry, and operating conditions. Rather than introducing a separate pressure--contact model, we represent this influence phenomenologically by taking the time-dependent heat-transfer coefficient on the bladder boundary as the control. This choice creates a mathematical challenge: the control appears in a Robin boundary condition as a coefficient multiplying the difference between the unknown rubber temperature and the prescribed bladder temperature. Consequently, the boundary control acts multiplicatively on the state, in addition to the nonlinear coupling between heat conduction and curing kinetics.

The choice of the curing time is of considerable practical importance. Insufficient curing may leave parts of the tire below the required conversion, whereas excessive curing can lead to overcuring or, depending on the formulation, reversion and deterioration of material properties. Prolonged heating also consumes energy and reduces production throughput. The simultaneous selection of the thermal boundary conditions and the duration of the process is consequently a relevant technical challenge. We address it as a \emph{time-optimal control problem}: the final curing time is an optimization variable, together with a time-dependent heat-transfer coefficient on the bladder boundary, and the objective balances short process duration against a prescribed terminal cure target and control regularization.

Optimal control of parabolic partial differential equations has a substantial mathematical literature; standard analytical tools for state equations, adjoint systems, and first-order conditions are developed, for example, in \cite{Troeltzsch}. More specifically, time-optimal control of semilinear parabolic equations has been studied by Kunisch and Wang \cite{KunischWang2016}, who establish a bang--bang property in a distributed-control setting. Time transformations have also proved useful for parabolic optimization problems with variable switching times, as demonstrated by Court, Kunisch, and Pfeiffer \cite{CourtKunischPfeiffer2018}. These studies provide relevant methodological context, although their state equations, control mechanisms, and objectives differ from the coupled curing model considered here.

The main mathematical contribution of this paper is the rigorous analysis of a \emph{strongly coupled parabolic--kinetic system}, both as a forward evolution problem and as the state constraint in a time-optimal control problem. The coupling is genuinely bidirectional: the degree of cure influences heat conduction through the cure-dependent thermal conductivity, while the temperature determines the nonlinear reaction rate; in addition, the exothermic curing reaction feeds back into the heat balance. We establish well-posedness, regularity, and stability for this coupled state system and then investigate existence of optimal controls, differentiability of the control-to-state mapping, and adjoint-based first-order necessary optimality conditions. A further difficulty is that the pressure-motivated heat-transfer coefficient enters multiplicatively in a Robin boundary condition, while the final curing time is optimized simultaneously. The analysis therefore addresses a coupled PDE--ODE system with a nonlinear boundary control and a free terminal time, rather than a single semilinear parabolic equation. For numerical optimization, we use the Python packages FEniCSx \cite{fenicsx} and \texttt{dolfinx-\allowbreak adjoint} \cite{dolfinx_adjoint} to generate adjoint-based gradients automatically and a Python optimization routine to update the control and final curing time.

The paper is organized as follows. Section~\ref{sec:model} introduces the physical curing model, formulates the free-final-time control problem, and transforms it to the unit time interval. Section~\ref{sec:state} develops the analysis of the coupled state system, including existence, uniqueness, regularity, and stability. Section~\ref{sec:control} treats existence of optimal controls, sensitivity, adjoints, and first-order optimality conditions. Finally, Section~\ref{sec:numerics} specifies representative material parameters and describes the numerical discretization and simulation setup, together with the adjoint-based Python optimization workflow.

\section{Model and time-optimal control problem}\label{sec:model}
\subsection{Physical-time formulation}
\begin{figure}[htbp]
  \centering
  \includegraphics[height=0.34\textheight]{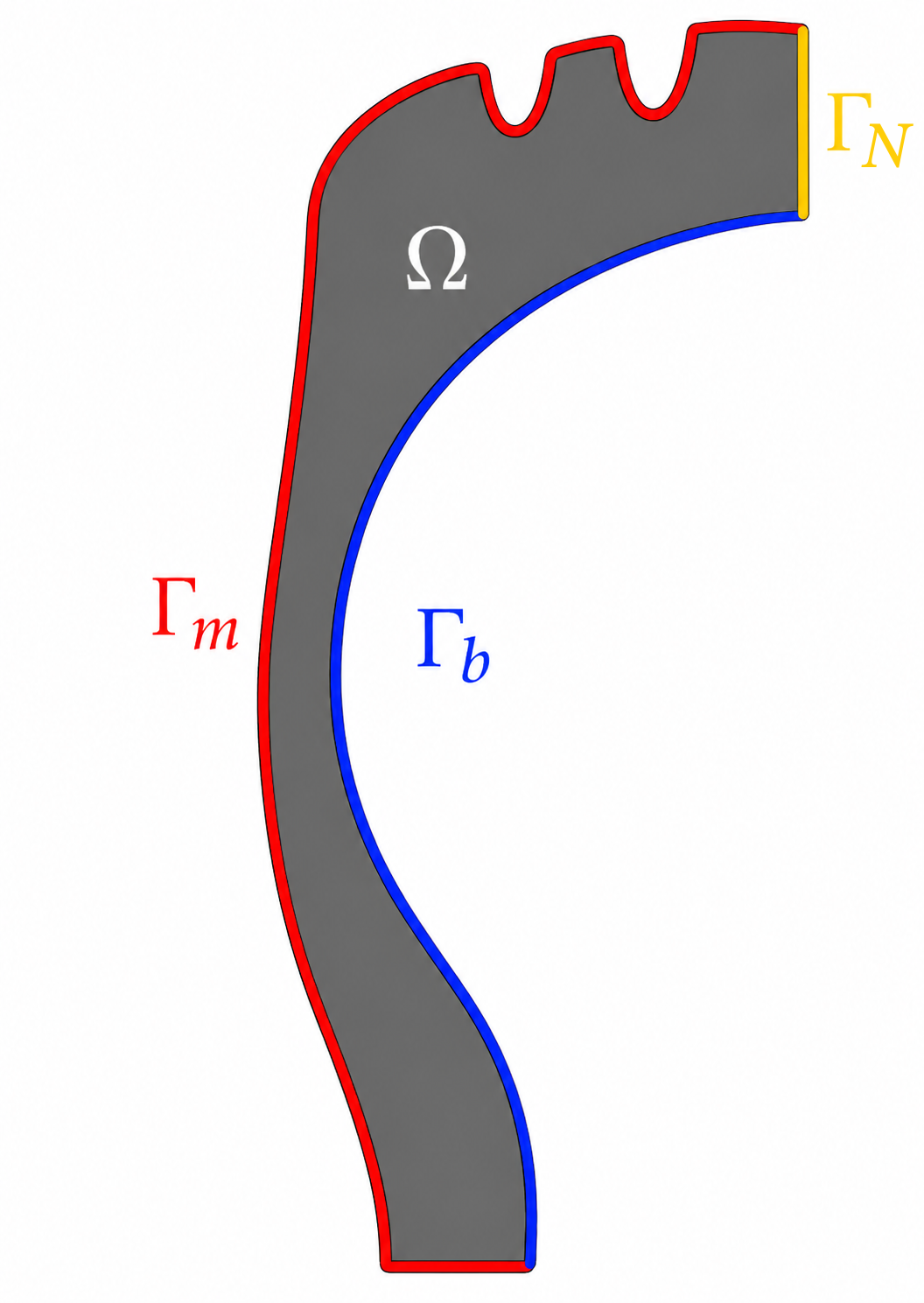}
  \caption{Computational domain and boundary decomposition. 
  Schematic representation of the rubber domain $\Omega$, the mold boundary $\Gamma_m$, the bladder boundary $\Gamma_b$, and the insulated boundary $\Gamma_N$.}
  \label{fig:domain}
\end{figure}

Let $\Omega\subset\mathbb R^2$ be the spatial domain occupied by the rubber compound, represented by a two-dimensional tire cross-section. Its boundary is decomposed into the mold boundary $\Gamma_m$, the bladder boundary $\Gamma_b$, and an insulated part $\Gamma_N$:
\[
 \partial\Omega=\overline{\Gamma_m}\cup\overline{\Gamma_b}\cup\overline{\Gamma_N}.
\]
The three boundary parts are assumed relatively open and pairwise disjoint, with their closures covering $\partial\Omega$. A schematic representation of the computational domain and its boundary decomposition is shown in Figure~\ref{fig:domain}.
 The state variables are the temperature $T(x,t)$ and the degree of cure $A(x,t)$, for $0<t<T_f$, where $T_f>0$ denotes the final curing time. The degree of cure takes values in $[0,1]$, where $A=0$ corresponds to uncured and $A=1$ to fully cured material.
 The rubber compound is characterized by its density $\rho>0$, its specific heat capacity $c_p>0$, and its specific heat of reaction $L$, that is, the heat released per unit mass during complete curing. We write $c=\rho c_p>0$ for the heat capacity per unit volume and $\ell=\rho L$ for the heat of reaction per unit volume. The thermal conductivity $k$ and the curing rate $f$ are given by
\begin{equation}\label{eq:kf}
 k(A)=k_u+(k_c-k_u)A=:k_u+\delta k A,\qquad
 f(A,T)=g(T)A^m(1-A)^n.
\end{equation}
Here $k_u>0$ and $k_c>0$ denote the thermal conductivities of the uncured and the fully cured material, respectively, so that $k(A)$ interpolates linearly between these two values. As described in Section~\ref{sec:introduction}, the curing rate $f$ is the product of a temperature-dependent factor $g(T)$ and a cure-dependent factor $A^m(1-A)^n$ with exponents $m>0$ and $n\ge1$; the latter vanishes for fully cured material. The function $g\in C_b^\infty(\R)$ is nonnegative; it agrees with a selected Arrhenius law over the relevant temperature range and is smoothly cut off outside that range. Its precise form is specified in \eqref{eq:g-arrhenius} in Section~\ref{subsec:model-data}.
The governing equations are
\begin{align}
 c\partial_tT-\operatorname{div}(k(A)\nabla T)&=\ell f(A,T)&&\text{in }\Om\times(0,T_f),\label{eq:physheat}\\
 \partial_t A&=f(A,T)&&\text{in }\Om\times(0,T_f).\label{eq:physode}
\end{align}
The boundary conditions are
\begin{align}
 k(A)\partial_nT+H(t)(T-\theta_b)&=0&&\text{on }\Gamma_b,\nonumber\\
 k(A)\partial_nT+h_m(T-\theta_m)&=0&&\text{on }\Gamma_m,\label{eq:physbc}\\
 k(A)\partial_nT&=0&&\text{on }\Gamma_N,\nonumber
\end{align}
and initial data $T(0)=\theta_0$, $A(0)=\alpha_0$, where $\theta_0$ and $\alpha_0$ are the initial temperature and the initial degree of cure.
Here $\partial_n$ denotes the derivative in the direction of the outward unit normal. The function $H\ge0$ is the time-dependent heat-transfer coefficient between bladder and rubber on $\Gamma_b$, which will serve as the control, and $h_m\ge0$ is the heat-transfer coefficient between mold and rubber on $\Gamma_m$. We assume that the bladder temperature $\theta_b$ and the mold temperature $\theta_m$ are constant. The homogeneous condition on $\Gamma_N$ means that no heat flows across this part of the boundary.

The aim is to choose the curing time $T_f$ and the bladder heat-transfer coefficient $H$ such that the curing process is as short as possible, while at the final time the degree of cure is close to a prescribed target distribution $\alpha^d\in L^2(\Omega)$; for instance, $\alpha^d$ may be a constant close to $1$ if the material is to be almost fully cured everywhere. The curing time is restricted to an interval $[\tau_{\min},\tau_{\max}]$ with $0<\tau_{\min}<\tau_{\max}$, and the heat-transfer coefficient is bounded by a technically achievable maximum $H_{\max}>0$. Accordingly, we define the set of admissible physical-time controls by
\[
\mathcal U_{\rm ad}^{\rm phys}=
\big\{(H,T_f):\ T_f\in[\tau_{\min},\tau_{\max}],\ 
H\in H^1(0,T_f),\ 0\le H\le H_{\max}\ \text{a.e. on }(0,T_f)\big\}.
\]
To balance these goals, we fix weights $\mu_1\ge0$ and $\mu_2>0$ and consider the objective
\begin{equation}\label{eq:physicalJ}
\begin{split}
J_{\rm phys}(T,A,H,T_f)={}&T_f+\frac{\mu_1}{2}\|A(T_f)-\alpha^d\|_{L^2(\Omega)}^2+\frac{\mu_2}{2}\int_0^{T_f}\bigl(|H(t)|^2+T_f^2|H_t(t)|^2\bigr)\,\dd t.
\end{split}
\end{equation}
Each term has a direct interpretation. The first term $T_f$ rewards short curing times, which saves energy and increases production throughput. The second term measures the deviation of the final degree of cure $A(T_f)$ from the target $\alpha^d$ over the whole domain; it drives the curing state towards the desired distribution and penalizes regions that are under- or overcured at the end of the process. Without this term, the shortest admissible time would always be optimal, regardless of whether the tire is sufficiently cured. The third term is a regularization of the control: it penalizes large heat-transfer coefficients as well as rapid changes of $H$ in time, which favors smooth, technically realizable bladder operation and is also needed for the mathematical analysis. The weights $\mu_1$ and $\mu_2$ determine the relative importance of reaching the target cure and of keeping the control moderate, compared with shortening the process.
The factor $T_f^2$ in the derivative penalty means that changes of $H$ are measured relative to the duration of the process rather than per unit of physical time. 
It is chosen for mathematical convenience, so that after the time transformation in Section~\ref{subsec:time-transformation}, the control penalty becomes $\frac{\mu_2}{2}T_f\|h\|_{H^1(0,1)}^2$, cf.\ Remark~\ref{rem:regularizer}.
The physical-time optimal control problem is to minimize $J_{\rm phys}(T,A,H,T_f)$ over $(H,T_f)\in\mathcal U_{\rm ad}^{\rm phys}$ and the associated states $(T,A)$ satisfying \eqref{eq:physheat}--\eqref{eq:physbc} and the initial conditions. The dependence of the physical-time control space on $T_f$ motivates the following normalization.

\subsection{Time transformation and normalized optimal control problem}\label{subsec:time-transformation}
To remove the dependence of the time horizon on the control, we apply the standard time-scaling transformation for free final time problems, which maps $(0,T_f)$ onto the fixed reference interval $(0,1)$ and turns $T_f$ into a scalar optimization parameter $\tau$.
Set $s=t/T_f\in(0,1)$, $\tau=T_f$, and
\[
 \theta(x,s)=T(x,\tau s),\quad \alpha(x,s)=A(x,\tau s),\quad h(s)=H(\tau s).
\]
We henceforth write $t$ in place of $s$ and put $Q=\Om\times(0,1)$. The normalized state equations become
\begin{align}
 c\theta_t-\tau\operatorname{div}(k(\alpha)\nabla\theta)&=\tau\ell f(\alpha,\theta)&&\text{in }Q,\label{eq:stateheat}\\
 \alpha_t&=\tau f(\alpha,\theta)&&\text{in }Q,\label{eq:stateode}
\end{align}
with
\begin{align}
 k(\alpha)\partial_n\theta+h(t)(\theta-\theta_b)&=0&&\text{on }\Gamma_b,\nonumber\\
 k(\alpha)\partial_n\theta+h_m(\theta-\theta_m)&=0&&\text{on }\Gamma_m,\label{eq:bc}\\
 k(\alpha)\partial_n\theta&=0&&\text{on }\Gamma_N,\nonumber
\end{align}
and $\theta(0)=\theta_0$, $\alpha(0)=\alpha_0$.

Let
\begin{equation}\label{eq:Uad}
 \mathcal U_{\rm ad}=\big\{(h,\tau):h\in H^1(0,1),\ 0\le h\le H_{\max}\ \text{a.e.},\ \tau_{\min}\le\tau\le\tau_{\max}\big\},
\end{equation}
where $0<\tau_{\min}<\tau_{\max}$. For a prescribed target $\alpha^d\in L^2(\Om)$, minimize
\begin{equation}\label{eq:J}
 \begin{split}
 J(\theta,\alpha,h,\tau)={}&\tau+\frac{\mu_1}{2}\norm{\alpha(1)-\alpha^d}_{L^2(\Om)}^2+\frac{\mu_2\tau}{2}\int_0^1\big(h(t)^2+|h'(t)|^2\big)\dd t,
 \end{split}
\end{equation}
subject to \eqref{eq:stateheat}--\eqref{eq:bc}, with $\mu_1\ge0$ and $\mu_2>0$. The optimization problem is denoted by $(\mathsf P)$.
\begin{remark}[Meaning of the regularization]\label{rem:regularizer}
The objective \eqref{eq:J} is defined in normalized time. In physical time its control penalty is
$\frac{\mu_2}{2}\int_0^{\tau}\big(H(t)^2+\tau^2|\partial_tH(t)|^2\big)\dd t$.
It is \emph{not} the normalization of $\int_0^\tau(H^2+|H_t|^2)\dd t$; the latter would lead to a factor $\tau^{-1}$ in front of $\int_0^1|h'|^2$. We retain exactly \eqref{eq:J} throughout.
\end{remark}

\section{Analysis of the state system}\label{sec:state}
\subsection{Assumptions}\label{subsec:assumptions}
We collect the hypotheses used in the state analysis and, subsequently, in the
optimal-control problem. The numbering \assref{ass:geometry}--\assref{ass:objective} will be used throughout.

\begin{description}[leftmargin=12mm,style=nextline]
\assitem{Geometry and boundary partition.}\label{ass:geometry}
The domain $\Omega\subset\mathbb R^2$ is a bounded Lipschitz domain.
There are relatively open, pairwise disjoint boundary subsets
$\Gamma_b,\Gamma_m,\Gamma_N$ whose closures cover $\partial\Omega$.

\assitem{Thermal parameters and conductivity.}\label{ass:thermal}
The density $\rho>0$, specific heat $c_p>0$, and heat of reaction $L>0$
are constants, so that $c=\rho c_p$ and $\ell=\rho L$.
The conductivity is $k(a)=k_c a + k_u (1- a) = k_u+\delta k\,a$ with $\delta k:=k_c-k_u$, where $k_u,k_c>0$.
Thus $0<k_{\min}\le k(a)\le k_{\max}$ for $a\in[0,1]$, where $k_{\min}=\min(k_u,k_c)$ and $k_{\max}=\max(k_u,k_c)$.

\assitem{Reaction kinetics.}\label{ass:kinetics}
The curing rate is given by \eqref{eq:kf}, i.e.\
$f(a,\theta)=g(\theta)a^m(1-a)^n$ for $(a,\theta)\in[0,1]\times\mathbb R$,
where the exponents satisfy $m>0$ and $n\ge1$, and
$g\in C_b^\infty(\mathbb R)$ is nonnegative.

\assitem{Initial and boundary data.}\label{ass:data}
$\theta_0\in H^1(\Omega)\cap L^\infty(\Omega)$,
$\alpha_0\in L^\infty(\Omega)$ with $\alpha_{\min}\le\alpha_0\le\alpha_{\max}$
almost everywhere in $\Omega$ for constants $0<\alpha_{\min}\le\alpha_{\max}<1$,
$\theta_b,\theta_m\in\mathbb R$ are constants,
and $h_m\ge0$ is constant.

\assitem{Admissible controls and time horizon.}\label{ass:controls}
$0<\tau_{\min}<\tau_{\max}<\infty$, $H_{\max}>0$, and
$(h,\tau)\in\mathcal U_{\rm ad}$ as defined in~\eqref{eq:Uad}.
In particular, $h\in H^1(0,1)$ and $0\le h\le H_{\max}$ almost everywhere.

\assitem{Objective data.}\label{ass:objective}
$\alpha^d\in L^2(\Omega)$, $\mu_1\ge0$, and $\mu_2>0$.

\end{description}

\begin{remark}\label{rem:exponents}
The conditions $m>0$ and $n\ge1$, together with $\alpha_{\min}>0$, guarantee
that $f$ is Lipschitz continuous along solutions of the curing equation;
see Lemma~\ref{lem:ode} below and its proof for details.
\end{remark}

\subsection{Curing equation}
\begin{lemma}[Curing equation]\label{lem:ode}
Let $\tau\in[\tau_{\min},\tau_{\max}]$ and let
$\theta:Q\to\mathbb R$ be measurable. Then the problem
\begin{equation}\label{eq:Av}
 \partial_t\alpha=\tau f(\alpha,\theta),\qquad
 \alpha(\cdot,0)=\alpha_0,
\end{equation}
admits a unique absolutely continuous solution for almost every
$x\in\Omega$, with
\[
 \alpha,\ \partial_t\alpha\in L^\infty(Q),\qquad
 \|\alpha\|_{L^\infty(Q)}+\|\partial_t\alpha\|_{L^\infty(Q)}\le C,
\]
where $C$ is independent of $\theta$ and $\tau$. In particular,
$\alpha\in C^{0,1}([0,1];L^\infty(\Omega))$. Moreover, there exists
$\delta_0>0$, independent of $\theta$ and $\tau$, such that
\begin{equation}\label{eq:inv}
 \alpha_{\min}\le\alpha(x,t)\le1-\delta_0
 \quad\text{for almost every }(x,t)\in Q.
\end{equation}
There are constants $L_a,L_\theta>0$, depending only on $g$, $m$, $n$,
$\alpha_{\min}$ and $\delta_0$, such that
\begin{equation}\label{eq:flip}
 |f(a_1,\vartheta_1)-f(a_2,\vartheta_2)|
 \le L_a|a_1-a_2|+L_\theta|\vartheta_1-\vartheta_2|
\end{equation}
for all $a_1,a_2\in[\alpha_{\min},1-\delta_0]$ and
$\vartheta_1,\vartheta_2\in\mathbb R$.
If $1\le r<\infty$ and $\theta_i\in L^r(Q)$, $i=1,2$, and
$\alpha_i$ are the corresponding solutions for the same $\tau$,
then for every $t\in[0,1]$,
\begin{equation}\label{eq:volterra-power}
 \|\alpha_1(t)-\alpha_2(t)\|_{L^r(\Omega)}^r
 \le C_r\int_0^t
 \|\theta_1(s)-\theta_2(s)\|_{L^r(\Omega)}^r\,\dd s.
\end{equation}
In particular, the solutions also satisfy
\begin{equation}\label{eq:volterra}
 \|\alpha_1(t)-\alpha_2(t)\|_{L^r(\Omega)}
 \le C\int_0^t\|\theta_1(s)-\theta_2(s)\|_{L^r(\Omega)}\,\dd s.
\end{equation}
The constants are uniform for admissible $\tau$. \end{lemma}
\begin{proof}
For almost every $x\in\Omega$, the map
$(t,a)\mapsto\tau g(\theta(x,t))a^m(1-a)_+^n$ is measurable in $t$
and locally Lipschitz in $a$ on a neighborhood of $[\alpha_{\min},1]$.
Here $(1-a)_+=\max\{1-a,0\}$; this extends $f$ beyond $a=1$, where
$(1-a)^n$ is not defined for non-integer $n$, and coincides with $f$ on
$[0,1]$. Since $n\ge1$, the extension is Lipschitz near $a=1$.
The map is uniformly bounded on this neighborhood, since $g$ is bounded. The
Carath\'eodory theorem \cite{Filippov1988} gives a unique local absolutely continuous
solution. Because $g\ge0$, the solution is nondecreasing, and uniqueness
at the equilibrium $a=1$ prevents it from crossing $1$. Hence
$\alpha_{\min}\le\alpha_0\le\alpha\le1$ as long as the solution exists.
Since $\alpha$ thus stays in a compact subset of the neighborhood above,
where the right-hand side is bounded, the local solution can be continued
to the whole time interval $[0,1]$.

Set $y=1-\alpha$. Since $n\ge1$ and $0\le y\le1$,
\[
 y_t=-\tau g(\theta)\alpha^m y^n
 \ge-\tau_{\max}\|g\|_\infty y.
\]
By the comparison principle for differential inequalities \cite{Walter1998},
we obtain
\[
 1-\alpha(x,t)\ge(1-\alpha_{\max})
 e^{-\tau_{\max}\|g\|_\infty}=:\delta_0>0.
\]
Also,
\[
 \|\partial_t\alpha\|_{L^\infty(Q)}
 \le\tau_{\max}\|g\|_\infty,
 \qquad\|\alpha\|_{L^\infty(Q)}\le1.
\]
The integral equation and these bounds give
$|\alpha(x,t)-\alpha(x,s)|\le\tau_{\max}\|g\|_\infty|t-s|$ for almost every
$x\in\Omega$ and all $s,t\in[0,1]$; hence
$\alpha\in C^{0,1}([0,1];L^\infty(\Omega))$ with a uniform bound.

The Lipschitz bound \eqref{eq:flip} follows from
$f(a,\vartheta)=g(\vartheta)a^m(1-a)^n$: $g$ and $g'$ are bounded by
\assref{ass:kinetics}, and $a\mapsto a^m(1-a)^n$ is smooth on
$[\alpha_{\min},1-\delta_0]$, since $\alpha_{\min}>0$, with values in $[0,1]$.
Subtracting the integral formulations $\alpha_i(t)=\alpha_0+\tau\int_0^t f(\alpha_i,\theta_i)\,\mathrm ds$ of the two cure equations
and applying Gronwall's inequality pointwise gives
\[
 |\alpha_1(x,t)-\alpha_2(x,t)|
 \le \tau_{\max}L_\theta e^{\tau_{\max}L_a t}
 \int_0^t|\theta_1(x,s)-\theta_2(x,s)|\,\dd s.
\]
For $r\ge1$, H\"older's inequality on $(0,t)$ implies
\[
 \left(\int_0^t|\theta_1-\theta_2|\,\dd s\right)^r
 \le t^{r-1}\int_0^t|\theta_1-\theta_2|^r\,\dd s.
\]
Integrating in $x$ and using $t\le1$ proves
\eqref{eq:volterra-power}. Minkowski's inequality applied to the
pointwise bound also yields \eqref{eq:volterra}. \end{proof}

\subsection{Weak formulation and preliminary estimates}
For a measurable $a:Q\to[0,1]$, a control $h$, $t\in[0,1]$, and $u,v\in H^1(\Om)$ define
\begin{equation}\label{eq:form}
 \mathbf a_{a,h}(t;u,v) :=\int_\Om k(a(t))\nabla u\cdot\nabla v\,\dd x
 +\int_{\Gamma_b}h(t)uv\,\dd S+h_m\int_{\Gamma_m}uv\,\dd S.
\end{equation}
For $v\in H^1(\Om)$ and almost every $t\in(0,1)$, the heat equation is understood as
\begin{equation}\label{eq:weakstate}
 c\langle\theta_t,v\rangle+\tau\mathbf a_{\alpha,h}(t;\theta,v)
 =\tau\ell(f(\alpha,\theta),v)+\tau\int_{\Gamma_b}h\theta_bv\,\dd S
 +\tau h_m\int_{\Gamma_m}\theta_mv\,\dd S,
\end{equation}
where $\langle\cdot,\cdot\rangle$ denotes the duality pairing between $H^1(\Om)'$ and $H^1(\Om)$.

\subsection{Existence of solutions to the state system}
\begin{lemma}[Linear Robin heat equation]\label{lem:linearrobin}
Let $\kappa\in L^\infty(Q)$ with $\partial_t\kappa\in L^\infty(Q)$ satisfy
$0<\kappa_{\min}\le\kappa\le\kappa_{\max}$, and let $h\in H^1(0,1)$
be nonnegative and bounded. For $F\in L^2(Q)$, the linear problem
\[
 c\partial_t u-\tau\operatorname{div}(\kappa\nabla u)=F
\]
with the Robin boundary conditions of the state system (with constant
bladder and mold temperatures), homogeneous Neumann condition on $\Gamma_N$,
and initial value $u(0)=\theta_0\in H^1(\Omega)$ admits a unique
weak solution satisfying
\[
 u\in H^1(0,1;L^2(\Omega))\cap L^\infty(0,1;H^1(\Omega)).
\]
In particular, $u\in H^{1,1}(Q)$, where
$H^{1,1}(Q)=H^1(0,1;L^2(\Omega))\cap L^2(0,1;H^1(\Omega))$.
\end{lemma}
\begin{proof}
By the trace inequality $H^1(\Om)\hookrightarrow L^2(\partial\Om)$
\cite[\S\,5.5]{Evans2010}, the form $(u,v) \mapsto \mathbf a_{a,h}(t;u,v)$
is bounded on $H^1(\Om)\times H^1(\Om)$, uniformly in $t$. Since
$h,h_m\ge0$, it satisfies a G\aa rding inequality,
cf.\ \cite[Sec.~8.2]{Roubicek2013}. Hence the standard Galerkin theory
for linear variational parabolic problems applies, see
\cite{LionsMagenes}. Since $F\in L^2(Q)$, the boundary data are
constant and $\theta_0\in L^2(\Om)$, this ensures the existence of a
unique weak solution $u\in L^2(0,1;H^1(\Om))$ with
$u_t\in L^2(0,1;H^1(\Om)')$. The stronger time
regularity follows from the energy estimate obtained by testing
with $u_t$, justified by approximation. We give this estimate in
detail below for the state system, where $\kappa=k(\alpha)$ and
$\|\kappa_t\|_{L^\infty(Q)}$ is controlled by Lemma~\ref{lem:ode}.
\end{proof}

\begin{theorem}[Existence of solutions to the coupled state system]\label{thm:existstate}
Under assumptions \assref{ass:geometry}--\assref{ass:controls}, for every admissible control
$(h,\tau)\in\mathcal U_{\rm ad}$, the coupled state system
\eqref{eq:stateheat}--\eqref{eq:bc} admits at least one weak solution
$(\theta,\alpha)$, that is, a pair with
\begin{equation}\label{eq:energy}
 \theta\in H^{1,1}(Q)\cap L^\infty(Q)\cap
 L^\infty(0,1;H^1(\Om)),\qquad
 \alpha,\ \partial_t\alpha\in L^\infty(Q),
\end{equation}
such that $\theta$ satisfies \eqref{eq:weakstate} for all $v\in H^1(\Om)$
and almost every $t\in(0,1)$, $\partial_t\alpha=\tau f(\alpha,\theta)$
almost everywhere in $Q$, $\theta(0)=\theta_0$ and $\alpha(0)=\alpha_0$.
There exist $C>0$ and $\delta_0>0$, independent of the admissible
control, such that
\begin{equation}\label{eq:stateuniform}
 \|\theta\|_{L^\infty(Q)}+
 \|\alpha\|_{L^\infty(Q)}+\|\partial_t\alpha\|_{L^\infty(Q)}\le C,
\end{equation}
and $\alpha_{\min}\le\alpha\le1-\delta_0$ almost everywhere in $Q$.
Moreover, for every $M>0$ there exists $C_M>0$ such that, for all
admissible controls with $\|h\|_{H^1(0,1)}\le M$,
\begin{equation}\label{eq:timehigher}
 \|\theta\|_{H^{1,1}(Q)}+
 \|\theta\|_{L^\infty(0,1;H^1(\Om))}\le C_M.
\end{equation}
\end{theorem}
\begin{proof}
\noindent\textbf{Step I (A priori estimates).}
Fix $(h,\tau)\in\mathcal U_{\rm ad}$ and suppose initially that
$(\theta,\alpha)$ is a sufficiently regular solution of the coupled
state system. Let $M>0$ be such that $\|h\|_{H^1(0,1)}\le M$. In the
following, $C$ is independent of this solution and of the admissible
control, while $C_M$ may additionally depend on $M$.
By Lemma~\ref{lem:ode},
$\alpha_{\min}\le\alpha\le1-\delta_0$ and
$\|\alpha_t\|_{L^\infty(Q)}\le C$. Consequently,
$k(\alpha)$ is uniformly elliptic,
$\|\partial_t k(\alpha)\|_{L^\infty(Q)}\le C$, and
$\tau\ell f(\alpha,\theta)$ is uniformly bounded in $L^2(Q)$.

Testing the heat equation with $\theta$, applying the trace inequality
and Young's inequality, and using the nonnegativity of the Robin
coefficients, we obtain
\[
 \frac c2\frac{\mathrm d}{\mathrm dt}\|\theta\|_2^2
 +\frac{\tau_{\min}k_{\min}}2\|\nabla\theta\|_2^2
 \le C(1+\|\theta\|_2^2).
\]
Gronwall's inequality therefore yields
\[
 \|\theta\|_{L^\infty(0,1;L^2(\Om))}
 +\|\theta\|_{L^2(0,1;H^1(\Om))}\le C.
\]
Next, formally choosing $v=\theta_t$ in the weak heat equation gives
\[
\begin{aligned}
 c\|\theta_t\|_2^2
 &+\tau\int_\Om k(\alpha)\nabla\theta\cdot\nabla\theta_t\,\dd x
 +\tau\int_{\Gamma_b}h(t)(\theta-\theta_b)\theta_t\,\dd S\\
 &+\tau h_m\int_{\Gamma_m}(\theta-\theta_m)\theta_t\,\dd S
 =\tau\ell(f(\alpha,\theta),\theta_t).
\end{aligned}
\]
This test is formal at the stated regularity level and can be justified
rigorously by Rothe's method \cite[Chap.~8]{Roubicek2013}. Since the bladder and mold temperatures $\theta_b,\theta_m$ are
independent of time, applying the product rule to the diffusion and
Robin terms yields
\[
\begin{aligned}
 c\|\theta_t\|_2^2
 &+\frac{\mathrm d}{\mathrm dt}\left[
 \frac\tau2\int_\Om k(\alpha)|\nabla\theta|^2\,\dd x
 +\frac\tau2\int_{\Gamma_b}h(t)|\theta-\theta_b|^2\,\dd S
 +\frac{\tau h_m}2\int_{\Gamma_m}|\theta-\theta_m|^2\,\dd S\right]\\
 &=\tau\ell(f(\alpha,\theta),\theta_t)
 +\frac\tau2\int_\Om \partial_t k(\alpha)|\nabla\theta|^2\,\dd x
 +\frac\tau2 h'(t)\|\theta-\theta_b\|_{L^2(\Gamma_b)}^2.
\end{aligned}
\]
The bound on $\partial_t k(\alpha)$, the trace inequality, and
$\|h'\|_{L^1(0,1)}\le\|h'\|_{L^2(0,1)}\le\|h\|_{H^1(0,1)}\le M$ (by the
Cauchy--Schwarz inequality on the unit interval) allow us to apply Young's
inequality and Gronwall's inequality. Together with the first
estimate and $\theta_0\in H^1(\Om)$, this gives
\begin{equation}\label{eq:timeenergyexact}
 \|\theta_t\|_{L^2(Q)}+
 \|\theta\|_{L^\infty(0,1;H^1(\Om))}\le C_M,
\end{equation}
and hence $\|\theta\|_{H^{1,1}(Q)}\le C_M$.
The same bounds apply to the auxiliary
linear problems used in Step II, by replacing the prescribed
coefficients and source in the identical calculations.

\medskip\noindent\textbf{Step II (Fixed-point argument).}
For each $\hat\theta\in L^2(Q)$, let $a$ be the solution of the
curing equation
\[
 a_t=\tau f(a,\hat\theta),\qquad a(0)=\alpha_0,
\]
and let $\theta$ be the solution of the linear Robin heat equation
(Lemma~\ref{lem:linearrobin})
with conductivity $k(a)$ and source $\tau\ell f(a,\hat\theta)$.
Define $\Phi:L^2(Q)\to L^2(Q)$ by
$\Phi(\hat\theta)=\theta$.
Step I shows that $\Phi$ maps a sufficiently large closed convex
ball into itself. The compact embedding \cite[Cor.~4]{Simon}
\[
 H^1(0,1;L^2(\Om))\cap L^2(0,1;H^1(\Om))
 \hookrightarrow\hookrightarrow L^2(Q)
\]
shows that its image is relatively compact.
For continuity, let $\hat\theta_j\to\hat\theta$ in $L^2(Q)$,
and denote by $a_j$ and $\theta_j=\Phi(\hat\theta_j)$ the
corresponding curing and heat solutions. Lemma~\ref{lem:ode}
yields $a_j\to a$ in $L^2(Q)$; after extracting a subsequence still indexed by $j$,
$a_j\to a$ and $\hat\theta_j\to\hat\theta$ almost everywhere.
The boundedness of $f$ on $Q$ and dominated
convergence give
$f(a_j,\hat\theta_j)\to f(a,\hat\theta)$ in $L^2(Q)$.
The estimates of Step I and compactness give, possibly after extracting a further subsequence,
$\theta_j\to\theta$ strongly in $L^2(Q)$ and weakly in
$L^2(0,1;H^1(\Om))$. For every $\varphi\in H^1(\Om)$,
\[
 \int_Q[k(a_j)-k(a)]\nabla\theta_j\cdot\nabla\varphi\,\dd x\,\dd t\to0,
\]
because $[k(a_j)-k(a)]\nabla\varphi\to0$ strongly in $L^2(Q)$,
while $\nabla\theta_j$ is bounded there. Passing to the limit in
the other terms identifies $\theta=\Phi(\hat\theta)$ by uniqueness
of the linear Robin problem. Every convergent subsequence has the
same limit, so $\Phi$ is continuous in $L^2(Q)$. Schauder's
fixed-point theorem now supplies the existence of a fixed point $\theta=\Phi(\theta)$; taking
$\alpha=a$ for the corresponding curing solution gives the coupled
state system. The bounds of Step I and Lemma~\ref{lem:ode}
yield the asserted regularity and the bounds
$\alpha_{\min}\le\alpha(x,t)\le1-\delta_0$ for almost every $(x,t)\in Q$.

\medskip\noindent\textbf{Step III (Pointwise bound for the temperature).}
Since the curing reaction generates heat, a constant upper comparison
function need not suffice. We therefore introduce a time-dependent
upper comparison function. Put
\[
 m_0=\min\{\operatorname*{ess\,inf}_{\Om}\theta_0,
                 \theta_b,\theta_m\},\qquad
 M_0=\max\{\operatorname*{ess\,sup}_{\Om}\theta_0,
                 \theta_b,\theta_m\},\qquad
 K=\frac{\tau_{\max}\ell\|g\|_\infty}{c}.
\]
Since $0\le f(\alpha,\theta)\le\|g\|_\infty$, the reaction source
satisfies $0\le\tau\ell f(\alpha,\theta)\le cK$.
Testing the weak heat equation with $w=(\theta-M_0-Kt)^+$,
we use the chain rule for the positive part to obtain
\[
 c(\theta_t,w)_{L^2(\Om)}
 =\frac c2\frac{\dd}{\dd t}\|w\|_{L^2(\Om)}^2
 +cK\int_\Om w\,\dd x.
\]
Moreover, wherever $w>0$, we have
$\theta-\theta_b\ge w$ and $\theta-\theta_m\ge w$, since
$M_0\ge\theta_b,\theta_m$. As $h(t),h_m\ge0$, the Robin terms satisfy
\[
\begin{aligned}
 \tau\int_{\Gamma_b}h(t)(\theta-\theta_b)w\,\dd S
 &\ge\tau\int_{\Gamma_b}h(t)w^2\,\dd S\ge0,\\
 \tau h_m\int_{\Gamma_m}(\theta-\theta_m)w\,\dd S
 &\ge\tau h_m\int_{\Gamma_m}w^2\,\dd S\ge0.
\end{aligned}
\]
Finally, by the definition of $K$ and the boundedness of $f$,
\[
 \tau\ell(f(\alpha,\theta),w)_{L^2(\Om)}
 \le cK\int_\Om w\,\dd x.
\]
Thus the positive source term is compensated by the additional term
arising from the time derivative. Using also
$\nabla\theta\cdot\nabla w=|\nabla w|^2$ almost everywhere,
we obtain, for almost every $t$,
\[
 \frac c2\frac{\dd}{\dd t}\|w(t)\|_{L^2(\Om)}^2
 +\tau k_{\min}\|\nabla w(t)\|_{L^2(\Om)}^2
 +\tau\int_{\Gamma_b}h(t)w^2\,\dd S
 +\tau h_m\int_{\Gamma_m}w^2\,\dd S\le0.
\]
Since $w(0)=0$, we conclude $w=0$ almost everywhere. Similarly,
testing with $(m_0-\theta)^+$ and using the
nonnegativity of the reaction source gives $\theta\ge m_0$.
Thus
\begin{equation}\label{eq:barrier}
 m_0\le\theta(x,t)\le M_0+Kt
 \quad\text{for almost every }(x,t)\in Q.
\end{equation}
Since $0\le t\le1$, we have $\theta\le M_0+K$, proving the
asserted $L^\infty(Q)$ estimate, uniformly over admissible controls.
\end{proof}

\subsection{Higher spatial regularity of the state system}
\begin{theorem}[Uniform higher spatial regularity]\label{thm:neumannmeyers}
Assume \assref{ass:geometry}--\assref{ass:controls}. There exists $p_*>2$, depending only on the set $\Omega$ and the ellipticity bounds $k_{\min}$ and $k_{\max}$, 
such that, for every $M>0$ and all admissible controls with
$\|h\|_{H^1(0,1)}\le M$, every solution of the coupled state system
from Theorem~\ref{thm:existstate} satisfies
\begin{equation}\label{eq:W1p}
 \theta\in L^2(0,1;W^{1,p_*}(\Om)),\qquad
 \|\theta\|_{L^2(0,1;W^{1,p_*}(\Om))}\le C_M.
\end{equation}
The constant $C_M$ depends on the admissible control only through $M$.
\end{theorem}
\begin{proof}
The estimate \eqref{eq:W1p} is an application of the classical
$W^{1,p}$-regularity theory of Meyers~\cite{Meyers1963} and
Gr\"oger~\cite{Groeger1989} for $p>2$.
Step~I recalls the general elliptic estimate, and Step~II applies it to
the heat equation and shows that the resulting bounds are uniform
over admissible controls with $\|h\|_{H^1(0,1)}\le M$.

\emph{Step I: The elliptic $W^{1,p}$ estimate.}
By \assref{ass:geometry}, $\Omega$ is a bounded Lipschitz domain. For $\kappa\in L^\infty(\Omega)$ consider the operator $A_\kappa:H^1(\Omega)\to H^1(\Omega)'$ defined by
\[
 \langle A_{\kappa}u,v\rangle
 :=\int_\Omega \kappa\nabla u\cdot\nabla v\,\dd x
 +k_{\min} \int_\Omega uv\,\dd x
\]
where $k_{\min}\le\kappa\le k_{\max}$ almost everywhere.
The form is uniformly bounded and coercive on $H^1(\Omega)$, since
\[
 \langle A_\kappa u,u\rangle
 \ge k_{\min} \|u\|_{H^1(\Omega)}^2.
\]
Lax--Milgram thus gives a uniformly bounded inverse at $p=2$.
The $W^{1,p}(\Omega)$ estimate then follows from \cite[Thm.~1]{Groeger1989}, which guarantees the existence of $p_*>2$ and a constant $C >0$ such that
\begin{equation}\label{eq:smoothmeyers}
 \|u\|_{W^{1,p_*}(\Omega)}\le
 C \|A_{\kappa}u\|_{(W^{1,p_*'}(\Omega))'},
 \qquad p_*'=\frac{p_*}{p_*-1}.
\end{equation}
The constant $C$ depends only on $\Omega$, $k_{\min}$ and $k_{\max}$, and not on the particular
coefficient $\kappa$.

\emph{Step II: Application to the heat equation.}
For almost every $t$ we set $\kappa=k(\alpha(t))$. By
Lemma~\ref{lem:ode} and assumption \assref{ass:thermal} we have $k_{\min}\le\kappa\le k_{\max}$ almost everywhere,
uniformly in time and over admissible controls. Dividing the weak heat
equation \eqref{eq:stateheat} by $\tau$ and adding $k_{\min}\int_\Omega\theta v\,\mathrm dx$
to both sides gives, for all $v\in H^1(\Omega)$,
\[
 \begin{split}
 \langle A_\kappa\theta(t),v\rangle
 ={}&\int_\Omega\Big(\ell f(\alpha,\theta)
 -\frac c\tau\theta_t+k_{\min}\theta\Big)v\,\mathrm dx\\
 &+\int_{\Gamma_b}h(t)(\theta_b-\theta)v\,\mathrm dS
 +h_m\int_{\Gamma_m}(\theta_m-\theta)v\,\mathrm dS
 =:\langle F(t),v\rangle.
 \end{split}
\]
The Robin terms thus appear as data on the right-hand side,
cf.~\cite[Rem.~13]{Groeger1989}. We show that
$F(t)\in(W^{1,p_*'}(\Omega))'$. Since $\Omega\subset\mathbb R^2$ and
$1<p_*'<2$, the space $W^{1,p_*'}(\Omega)$ embeds into $L^2(\Omega)$,
and its trace operator maps into $L^s(\partial\Omega)$ with
$s=p_*'/(2-p_*')>1$. Moreover, the trace of $\theta(t)\in H^1(\Omega)$
lies in $L^r(\partial\Omega)$ for every $r<\infty$, in particular for
$r=s'$. By the definition~\eqref{eq:kf} of $f$, the boundedness of
$g$ from \assref{ass:kinetics}, and Lemma~\ref{lem:ode}, we have
$0\le f(\alpha,\theta)\le\|g\|_\infty$. Using this bound,
$0\le h\le H_{\max}$, and Hölder's inequality, we obtain
\[
 \|F(t)\|_{(W^{1,p_*'}(\Omega))'}
 \le C\big(1+\|\theta_t(t)\|_2+\|\theta(t)\|_{H^1(\Omega)}\big),
\]
with $C$ independent of $t$ and of the admissible control.
By \cite[Thm.~1]{Groeger1989}, $A_\kappa$ maps $W^{1,p_*}(\Omega)$
onto $(W^{1,p_*'}(\Omega))'$, so there exists $w\in W^{1,p_*}(\Omega)$
with $A_\kappa w=F(t)$. Since $w\in H^1(\Omega)$ and $A_\kappa$ is coercive on
$H^1(\Omega)$, uniqueness gives $w=\theta(t)$. Hence, by
\eqref{eq:smoothmeyers},
\[
 \|\theta(t)\|_{W^{1,p_*}(\Omega)}
 \le C\big(1+\|\theta_t(t)\|_2+\|\theta(t)\|_{H^1(\Omega)}\big).
\]
Squaring and integrating in time, then using the bounds on
$\theta_t$ in $L^2(Q)$ and on $\theta$ in $L^\infty(0,1;H^1(\Omega))$
from \eqref{eq:timehigher}, which depend on $M$, proves \eqref{eq:W1p}.

\end{proof}

\subsection{Uniqueness and Lipschitz stability of the solution operator}
\begin{theorem}[Uniqueness of the state]\label{thm:stateunique}
Under assumptions \assref{ass:geometry}--\assref{ass:controls}, for every
$(h,\tau)\in\mathcal U_{\rm ad}$ the state system has exactly one
weak solution in the sense of Theorem~\ref{thm:existstate}.
\end{theorem}
\begin{proof}
Existence follows from Theorem~\ref{thm:existstate}. For uniqueness,
let $(\theta_i,\alpha_i)$, $i=1,2$, be two solutions for the same
$(h,\tau)$, fix $M>0$ with $\|h\|_{H^1(0,1)}\le M$, and put
$w=\theta_1-\theta_2$ and $z=\alpha_1-\alpha_2$. Let $p_*>2$ be the
exponent from Theorem~\ref{thm:neumannmeyers} and set
$q_*=2p_*/(p_*-2)$, so that $1/q_*+1/p_*=1/2$.
We first prove uniqueness on $(0,T)$, where $0<T\le 1$
will be chosen sufficiently small. By the stability
estimate~\eqref{eq:volterra} with $r=q_*$, the Cauchy--Schwarz
inequality in time, and the embedding $H^1(\Om)\hookrightarrow L^{q_*}(\Omega)$,
valid in two dimensions for every finite exponent, we obtain
\[
 \|z\|_{L^\infty(0,T;L^{q_*})}
 \le C T^{1/2}\|w\|_{L^2(0,T;H^1(\Om))}.
\]
Testing the difference of the heat equations \eqref{eq:stateheat} with $w$, using
$|k(\alpha_1)-k(\alpha_2)| = |\delta k \; z | \le C|z|$, which follows from the definition of $k$ in \eqref{eq:kf},
the Lipschitz bound \eqref{eq:flip} for the reaction term, H\"older's
inequality, and Gronwall's inequality (recall $w(0)=0$), gives
\[
 \|w\|_{L^\infty(0,T;L^2(\Om))}+\|w\|_{L^2(0,T;H^1(\Om))}
 \le C\bigl(T^{1/2}+\|\nabla\theta_2\|_{L^2(0,T;L^{p_*})}\bigr)
 \|z\|_{L^\infty(0,T;L^{q_*})}.
\]
Substituting the curing estimate into the heat estimate and writing
\[
 X_T:=\|w\|_{L^\infty(0,T;L^2(\Om))}+\|w\|_{L^2(0,T;H^1(\Om))},
\]
we obtain
\[
 X_T\le C T^{1/2}\bigl(T^{1/2}
   +\|\nabla\theta_2\|_{L^2(0,T;L^{p_*})}\bigr)X_T.
\]
By \eqref{eq:W1p} and $T\le1$,
$\|\nabla\theta_2\|_{L^2(0,T;L^{p_*})}\le\|\nabla\theta_2\|_{L^2(0,1;L^{p_*})}\le C_M$,
and therefore
\[
 X_T\le C T^{1/2}(1+C_M)X_T.
\]
We choose $T\in(0,1]$ so small that $C T^{1/2}(1+C_M)<1$.
Thus $X_T=0$, and the curing estimate gives $z=0$ on $(0,T)$.
Since $T$ depends only on $M$ and not on the starting point of the time
interval, a standard continuation argument yields uniqueness on $(0,1)$.
\end{proof}

By Theorems~\ref{thm:existstate} and~\ref{thm:stateunique}, the solution operator is well defined:
\[
 S:\mathcal U_{\rm ad}\longrightarrow
 \bigl(L^\infty(0,1;L^2(\Om))\cap L^2(0,1;H^1(\Om))\bigr)
 \times L^\infty(0,1;L^r(\Omega)),\qquad
 S(h,\tau)=(\theta,\alpha),
\]
where $1\le r<\infty$ is arbitrary and $(\theta,\alpha)$ is the
unique state associated with $(h,\tau)$.

\begin{theorem}[Lipschitz stability]\label{thm:stability}
Under assumptions \assref{ass:geometry}--\assref{ass:controls}, for every finite $r\ge1$ and
$M>0$ there exists $C_{M,r}>0$ such that, for
$(h_i,\tau_i)\in\mathcal U_{\rm ad}$ with
$\|h_i\|_{H^1(0,1)}\le M$ and
$(\theta_i,\alpha_i)=S(h_i,\tau_i)$,
\begin{equation}\label{eq:stability}
\begin{aligned}
 \|\theta_1&-\theta_2\|_{L^\infty(0,1;L^2(\Om))\cap L^2(0,1;H^1(\Om))}
 +\|\alpha_1-\alpha_2\|_{L^\infty(0,1;L^r(\Omega))}\\
 &\le C_{M,r}\bigl(\|h_1-h_2\|_{C([0,1])}+|\tau_1-\tau_2|\bigr)
 \le C_{M,r}\bigl(\|h_1-h_2\|_{H^1(0,1)}+|\tau_1-\tau_2|\bigr).
\end{aligned}
\end{equation}
Thus $S$ is Lipschitz continuous on bounded subsets of its control domain.
\end{theorem}
\begin{proof}
Let $f_i=f(\alpha_i,\theta_i)$, and set
$w=\theta_1-\theta_2$, $z=\alpha_1-\alpha_2$ and
$\delta\tau=\tau_1-\tau_2$. Subtraction of the weak heat equations gives
\begin{align}\label{eq:diffweak}
 c\langle w_t,v\rangle+\tau_1\mathbf a_{\alpha_1,h_1}(t;w,v)
={}&-\tau_1\delta k\int_\Omega z\nabla\theta_2\cdot\nabla v\,\dd x
 -\delta\tau\int_\Omega k(\alpha_2)\nabla\theta_2\cdot\nabla v\,\dd x\nonumber\\
&+\ell\int_\Omega(\tau_1f_1-\tau_2f_2)v\,\dd x
 -\int_{\Gamma_b}(\tau_1h_1-\tau_2h_2)(\theta_2-\theta_b)v\,\dd S\nonumber\\
&-\delta\tau h_m\int_{\Gamma_m}(\theta_2-\theta_m)v\,\dd S,
\end{align}
for the heat difference, where $\mathbf a_{\alpha_1,h_1}(t;w,v)$ is defined in \eqref{eq:form}, while the cure difference satisfies
\begin{equation}\label{eq:diffode}
 z_t=\tau_1(f_1-f_2)+\delta\tau f_2,\qquad z(0)=0.
\end{equation}
For every finite $r\ge1$ and all $0\le s\le t\le1$, it holds that
\begin{equation}\label{eq:zvol}
 \|z(t)\|_{L^r(\Omega)}
 \le C_r\left(\|z(s)\|_{L^r(\Omega)}
 +\int_s^t\|w(\sigma)\|_{L^r(\Omega)}\,\dd\sigma
 +|\delta\tau|(t-s)\right).
\end{equation}
This follows by the same procedure as in the proof of
Lemma~\ref{lem:ode}: we integrate \eqref{eq:diffode} over $(s,t)$, use
the Lipschitz continuity \eqref{eq:flip} of $f$ and the bound
$0\le f_2\le\|g\|_\infty$, and apply Gronwall's inequality pointwise
in $x$.
Let $q_*=2p_*/(p_*-2)$ with $p_*$ from Theorem~\ref{thm:neumannmeyers}. Since
$1/q_*+1/p_*+1/2=1$, the conductivity difference satisfies
\[
 \left|\int_\Omega z\nabla\theta_2\cdot\nabla w\,\dd x\right|
 \le \|z\|_{L^{q_*}(\Omega)}\|\nabla\theta_2\|_{L^{p_*}(\Omega)}\|\nabla w\|_{L^2(\Omega)}.
\]
Set $D=\|h_1-h_2\|_{C([0,1])}+|\delta\tau|$ and let
$I=(s,t)\subset(0,1)$. We apply \eqref{eq:zvol} with $r=q_*$ on $(s,u)$
for $u\in I$. By the embedding $H^1(\Om)\hookrightarrow L^{q_*}(\Omega)$ and the
Cauchy--Schwarz inequality in time, taking the supremum over $u\in I$
yields
\begin{equation}\label{eq:zintervaluniform}
 Z_I:=\|z\|_{L^\infty(I;L^{q_*}(\Omega))}
 \le C\bigl(\|z(s)\|_{L^{q_*}(\Omega)}+D+|I|^{1/2}\|w\|_{L^2(I;H^1(\Om))}\bigr).
\end{equation}
Testing the heat difference equation \eqref{eq:diffweak} by $w$,
we use the H\"older estimate above for the conductivity difference,
and the Lipschitz bound \eqref{eq:flip} and the bound $0\le f_2\le\|g\|_\infty$ for the reaction term. 
The remaining terms are bounded using the trace inequality $H^1(\Omega)\hookrightarrow L^2(\partial\Omega)$
and the bound on $\theta_2$ in $L^\infty(0,1;H^1(\Omega))$ from Theorem~\ref{thm:existstate}.
With Young's inequality, we obtain
\[
\begin{aligned}
 \frac{c}{2}\frac{\mathrm d}{\mathrm dt}\|w\|_{L^2(\Omega)}^2
 +\frac{\tau_{\min}k_{\min}}2\|\nabla w\|_{L^2(\Omega)}^2
 \le{}& C_M \bigl(\|w\|_{L^2(\Omega)}^2+\|z\|_{L^{q_*}(\Omega)}^2+D^2\bigr)\\
 &+C\|\nabla\theta_2\|_{L^{p_*}(\Omega)}^2\|z\|_{L^{q_*}(\Omega)}^2.
\end{aligned}
\]
Set $W_I:=\|w\|_{L^\infty(I;L^2(\Om))}+\|w\|_{L^2(I;H^1(\Om))}$. We integrate the above
estimate over $(s,u)$ for $u\in I$ and apply Gronwall's inequality.
Taking the supremum over $u\in I$ and then square roots yields
\[
 W_I\le C_M\left(\|w(s)\|_{L^2(\Omega)}+D+
 (|I|^{1/2}+\|\nabla\theta_2\|_{L^2(I;L^{p_*}(\Omega))})Z_I\right).
\]
We insert \eqref{eq:zintervaluniform} for $Z_I$ and use
$\|w\|_{L^2(I;H^1(\Om))}\le W_I$.
Since $\|\nabla\theta_2\|_{L^2(I;L^{p_*}(\Omega))}\le C_M$ by \eqref{eq:W1p},
the coefficient of $W_I$ on the right-hand side is then at most
\[
 C_M|I|^{1/2}\bigl(|I|^{1/2}+C_M\bigr)\le C_M|I|^{1/2}(1+C_M).
\]
Choose a length $\delta>0$, depending only on the control bound
$M$ and the structural constants, such that this coefficient is less
than $1/2$ whenever $|I|\le\delta$. Absorption gives
\[
 W_I+Z_I\le C_M\bigl(\|w(s)\|_{L^2(\Omega)}+\|z(s)\|_{L^{q_*}(\Omega)}+D\bigr).
\]
A finite partition of $[0,1]$ into intervals of length at most
$\delta$ gives, since $w(0)=z(0)=0$,
\begin{equation}\label{eq:stabilityC}
 \|w\|_{L^\infty(0,1;L^2(\Om))\cap L^2(0,1;H^1(\Om))}
 +\|z\|_{L^\infty(0,1;L^{q_*}(\Omega))}
 \le C_M D
 \le C_M\bigl(\|h_1-h_2\|_{H^1(0,1)}+|\delta\tau|\bigr),
\end{equation}
where the last inequality follows from the embedding
$H^1(0,1)\hookrightarrow C([0,1])$.
For any other finite $r$, we apply \eqref{eq:zvol} with $s=0$. Since
$z(0)=0$, the embedding $H^1(\Om)\hookrightarrow L^r(\Omega)$, the
Cauchy--Schwarz inequality in time, and \eqref{eq:stabilityC} yield
$\|z\|_{L^\infty(0,1;L^r(\Omega))}\le C_{M,r}D$.
\end{proof}

\section{Optimal control: existence, sensitivity, and first-order conditions}\label{sec:control}
\subsection{Existence of an optimal control}
We consider the normalized time-optimal control problem $(\mathsf P)$ defined by
\eqref{eq:Uad}--\eqref{eq:J}, subject to the state system
\eqref{eq:stateheat}--\eqref{eq:bc}. The well-posedness and stability results
of Section~\ref{sec:state} provide the compactness and continuity needed for
the direct method of the calculus of variations.

\begin{theorem}[Existence]\label{thm:opt}
Assume \assref{ass:geometry}--\assref{ass:objective}. In particular, let
$\alpha^d\in L^2(\Omega)$, $\mu_1\ge0$, $\mu_2>0$,
$0<\tau_{\min}<\tau_{\max}<\infty$, and $H_{\max}>0$.
Then problem $(\mathsf P)$ admits at least one global minimizer
$(\widetilde{h},\widetilde{\tau})\in\mathcal U_{\rm ad}$, with its uniquely associated state
$(\widetilde{\theta},\widetilde{\alpha})$.
\end{theorem}
\begin{proof}
The admissible set $\mathcal U_{\rm ad}$ is nonempty: the zero control
$h=0$ together with any $\tau\in[\tau_{\min},\tau_{\max}]$ is admissible.
The objective is bounded below by $\tau_{\min}$, since all penalty
terms are nonnegative. Let
$\{(h_j,\tau_j)\}_{j\in\mathbb N}\subset\mathcal U_{\rm ad}$
be a minimizing sequence, and denote by
$\{(\theta_j,\alpha_j)\}_{j\in\mathbb N}$ its associated states.
Since the objective values are bounded along this sequence and
$\tau_j\ge\tau_{\min}>0$, the regularization term in \eqref{eq:J} gives
\[
 \sup_{j\in\mathbb N}\|h_j\|_{H^1(0,1)}<\infty.
\]
The interval constraints also imply that $\{\tau_j\}_{j\in\mathbb N}$
is bounded. By weak compactness in $H^1(0,1)$, the compact embedding
$H^1(0,1)\hookrightarrow C([0,1])$, and subsequence extraction, there
exist $\widetilde h\in H^1(0,1)$ and $\widetilde\tau\in[\tau_{\min},\tau_{\max}]$ such that
\[
 h_j\rightharpoonup\widetilde h\quad\text{in }H^1(0,1),\qquad
 h_j\longrightarrow\widetilde h\quad\text{in }C([0,1]),\qquad
 \tau_j\longrightarrow\widetilde\tau\quad\text{in }\mathbb R.
\]
Uniform convergence preserves the pointwise bounds
$0\le\widetilde h\le H_{\max}$ on $[0,1]$; hence $(\widetilde h,\widetilde\tau)\in\mathcal U_{\rm ad}$.

Let $(\widetilde\theta,\widetilde\alpha)$ be the state associated with $(\widetilde h,\widetilde\tau)$.
Choose $M>0$ such that $\|h_j\|_{H^1(0,1)}\le M$ for all $j$. By weak
lower semicontinuity of the norm, also
$\|\widetilde h\|_{H^1(0,1)}\le M$. Theorem~\ref{thm:stability} with
$r=2$ therefore yields
\[
\begin{aligned}
 &\|\theta_j-\widetilde\theta\|_{L^\infty(0,1;L^2(\Om))\cap L^2(0,1;H^1(\Om))}
 +\|\alpha_j-\widetilde\alpha\|_{L^\infty(0,1;L^2(\Omega))}\\
 &\qquad\le C_M\bigl(\|h_j-\widetilde h\|_{C([0,1])}
 +|\tau_j-\widetilde\tau|\bigr)\longrightarrow0.
\end{aligned}
\]
Since $\alpha_j,\widetilde\alpha\in C^{0,1}([0,1];L^\infty(\Omega))
\hookrightarrow C([0,1];L^2(\Omega))$ by Lemma~\ref{lem:ode}, it follows in particular that
\[
 \alpha_j(\cdot,1)\longrightarrow\widetilde\alpha(\cdot,1)
 \quad\text{in }L^2(\Omega).
\]
Consequently, the terminal tracking term converges. Weak lower semicontinuity of the $H^1(0,1)$ norm gives
\[
 \|\widetilde h\|_{H^1(0,1)}^2
 \le\liminf_{j\to\infty}\|h_j\|_{H^1(0,1)}^2.
\]
As $\tau_j\to\widetilde\tau>0$ and the norms are nonnegative, it follows that
\[
 \widetilde\tau\|\widetilde h\|_{H^1(0,1)}^2
 \le\liminf_{j\to\infty}\tau_j\|h_j\|_{H^1(0,1)}^2.
\]
Combining these facts in \eqref{eq:J} yields
\[
 J(\widetilde\theta,\widetilde\alpha,\widetilde h,\widetilde\tau)
 \le\liminf_{j\to\infty}
 J(\theta_j,\alpha_j,h_j,\tau_j)
 =\inf_{(h,\tau)\in\mathcal U_{\rm ad}}
 J(S(h,\tau),h,\tau).
\]
Thus $(\widetilde h,\widetilde\tau)$ is a global minimizer, with associated state
$(\widetilde\theta,\widetilde\alpha)$.
\end{proof}

\subsection{G\^ateaux differentiability of the solution operator}
Fix $(h,\tau)\in\mathcal U_{\rm ad}$ and its state $(\theta,\alpha)$.
By \assref{ass:kinetics} and Lemma~\ref{lem:ode}, the partial derivatives
$\dfalpha$ and $\dftheta$ are bounded on $Q$.
For $(\eta,\sigma)\in H^1(0,1)\times\R$, the linearized variables
$(\xi,\zeta)$ satisfy $\xi(0)=0$, $\zeta(0)=0$,
\begin{equation}\label{eq:linode}
 \zeta_t=\tau\bigl(\dfalpha\,\zeta+\dftheta\,\xi\bigr)+\sigma f(\alpha,\theta)
 \qquad\text{a.e. in }Q,
\end{equation}
and, for every $v\in H^1(\Om)$ and almost every $t\in(0,1)$,
\begin{align}\label{eq:linheat}
 c\dual{\xi_t}{v}+\tau\mathbf a_{\alpha,h}(t;\xi,v)
 ={}&-\tau\delta k\int_\Om\zeta\nabla\theta\cdot\nabla v\,\dd x
 +\tau\ell\int_\Om\bigl(\dfalpha\,\zeta+\dftheta\,\xi\bigr)v\,\dd x\nonumber\\
 &+\sigma\ell\int_\Om f(\alpha,\theta)v\,\dd x
 -\sigma\int_\Om k(\alpha)\nabla\theta\cdot\nabla v\,\dd x\nonumber\\
 &-\int_{\Gamma_b}(\tau\eta+\sigma h)(\theta-\theta_b)v\,\dd S
 -\sigma h_m\int_{\Gamma_m}(\theta-\theta_m)v\,\dd S.
\end{align}
\begin{proposition}[Well-posedness of the linearized system]\label{prop:linear}
Let $p_*>2$ be the exponent from Theorem~\ref{thm:neumannmeyers} and
set $q_*=2p_*/(p_*-2)$. For every $(\eta,\sigma)\in H^1(0,1)\times\R$,
the system \eqref{eq:linode}--\eqref{eq:linheat} with zero initial data
has a unique solution
\[
 \xi\in L^2(0,1;H^1(\Om))\cap H^1(0,1;H^1(\Om)'),\qquad
 \zeta\in W^{1,1}(0,1;L^{q_*}(\Om)).
\]
Moreover, for every $1\le r<\infty$ there exists $C_r>0$, independent of
$(\eta,\sigma)$, such that
\begin{equation}\label{eq:linest}
 \|\xi\|_{L^\infty(0,1;L^2(\Om))\cap L^2(0,1;H^1(\Om))}
 +\|\zeta\|_{L^\infty(0,1;L^r(\Om))}
 \le C_r\bigl(\|\eta\|_{H^1(0,1)}+|\sigma|\bigr).
\end{equation}
More generally, let $F\in L^2(0,1;H^1(\Om)')$ and
$G\in L^1(0,1;L^{q_*}(\Om))$. If the terms containing $\eta$ and
$\sigma$ are replaced by $F$ in the heat equation and by $G$ in the cure
equation, the resulting system has a unique solution in the same spaces,
and there exists $C>0$, independent of $F$ and $G$, such that
\begin{equation}\label{eq:linestforced}
 \hspace{-0.25cm}\|\xi\|_{L^\infty(0,1;L^2(\Om))\cap L^2(0,1;H^1(\Om))}
 +\|\zeta\|_{L^\infty(0,1;L^{q_*}(\Om))}
 \le C\bigl(\|F\|_{L^2(0,1;H^1(\Om)')}
 +\|G\|_{L^1(0,1;L^{q_*}(\Om))}\bigr).
\end{equation}
\end{proposition}
\begin{proof}
  We first prove existence and uniqueness for general $F$ and $G$. We then
  derive \eqref{eq:linestforced}, and finally \eqref{eq:linest} as a special
  case. Throughout the proof, $C$ may depend on the fixed control and its
  state, but not on $F$, $G$, or $(\eta,\sigma)$.
  
  \emph{Step I: Existence and uniqueness.}
  Let $I=(s,t)\subset(0,1)$ and let $\xi_s\in L^2(\Om)$ and
  $\zeta_s\in L^{q_*}(\Om)$ be given initial values at time $s$. For
  $\widehat\xi\in L^2(I;H^1(\Om))$, let $\zeta$ be the solution of
  \begin{equation}\label{eq:linodetrial}
   \zeta_t=\tau\bigl(\dfalpha\,\zeta+\dftheta\,\widehat\xi\,\bigr)+G,
   \qquad \zeta(s)=\zeta_s.
  \end{equation}
  Since $\dfalpha$ and $\dftheta$ are bounded, the variation-of-constants
  formula \cite[\S\,2.II]{Walter1998}, applied for a.e.\ $x\in\Om$, and
  Minkowski's integral inequality yield, for $u\in I$,
  \begin{equation}\label{eq:linodebound}
   \|\zeta(u)\|_{L^{q_*}(\Om)}
   \le C\Bigl(\|\zeta_s\|_{L^{q_*}(\Om)}
   +\int_s^u\bigl(\|\widehat\xi(\varrho)\|_{L^{q_*}(\Om)}
   +\|G(\varrho)\|_{L^{q_*}(\Om)}\bigr)\,\dd\varrho\Bigr).
  \end{equation}
  In particular, $\zeta\in L^\infty(I;L^{q_*}(\Om))$. By H\"older's
  inequality with $1/q_*+1/p_*=1/2$ and \eqref{eq:W1p}, we have
  $\zeta\nabla\theta\in L^2(I;L^2(\Om))$. Hence the linear heat equation
  \begin{equation}\label{eq:linheattrial}
  \begin{aligned}
   c\dual{\xi_t}{v}+\tau\mathbf a_{\alpha,h}(\cdot;\xi,v)
   ={}&-\tau\delta k\int_\Om\zeta\nabla\theta\cdot\nabla v\,\dd x\\
   &+\tau\ell\int_\Om\bigl(\dfalpha\,\zeta+\dftheta\,\xi\bigr)v\,\dd x
   +\dual{F}{v}
  \end{aligned}
  \end{equation}
  for all $v\in H^1(\Om)$, with $\xi(s)=\xi_s$, has a unique solution
  $\xi\in L^2(I;H^1(\Om))\cap H^1(I;H^1(\Om)')\hookrightarrow C(\overline I;L^2(\Om))$; see
  \cite[Chap.~3, Thm.~4.1]{LionsMagenes}. This defines a map $\Psi:L^2(I;H^1(\Om))\to L^2(I;H^1(\Om))$,
  $\Psi(\widehat\xi)=\xi$, whose fixed points are exactly the solutions of
  the coupled system on $I$.
  
  We show that $\Psi$ is a contraction if $|I|$ is sufficiently small. Let
  $\widehat\xi_1,\widehat\xi_2\in L^2(I;H^1(\Om))$, and let $\zeta_i$ and
  $\xi_i=\Psi(\widehat\xi_i)$ be the corresponding solutions. The
  difference $\zeta_1-\zeta_2$ satisfies \eqref{eq:linodetrial} with
  $\widehat\xi=\widehat\xi_1-\widehat\xi_2$, $G=0$ and zero initial value.
  By \eqref{eq:linodebound}, the embedding $H^1(\Om)\hookrightarrow L^{q_*}(\Om)$,
  and the Cauchy--Schwarz inequality in time,
  \[
   \|\zeta_1-\zeta_2\|_{L^\infty(I;L^{q_*}(\Om))}
   \le C|I|^{1/2}\|\widehat\xi_1-\widehat\xi_2\|_{L^2(I;H^1(\Om))}.
  \]
  We test the difference of the heat equations with $\xi_1-\xi_2$. As in
  the proof of Theorem~\ref{thm:stability}, H\"older's, Young's, and
  Gronwall's inequalities give
  \[
   \|\xi_1-\xi_2\|_{L^2(I;H^1(\Om))}
   \le C\bigl(|I|^{1/2}+\|\nabla\theta\|_{L^2(I;L^{p_*}(\Om))}\bigr)
   \|\zeta_1-\zeta_2\|_{L^\infty(I;L^{q_*}(\Om))}.
  \]
  Combining both estimates and using \eqref{eq:W1p}, we obtain
  \[
   \|\Psi(\widehat\xi_1)-\Psi(\widehat\xi_2)\|_{L^2(I;H^1(\Om))}
   \le C|I|^{1/2}\|\widehat\xi_1-\widehat\xi_2\|_{L^2(I;H^1(\Om))}.
  \]
  Thus $\Psi$ is a contraction if $|I|$ is sufficiently small. The required
  length depends neither on $s$ nor on the initial values $\xi_s$ and
  $\zeta_s$. Since $\xi\in C(\overline I;L^2(\Om))$ and
  $\zeta\in C(\overline I;L^{q_*}(\Om))$, we can apply Banach's fixed-point
  theorem successively on finitely many intervals, starting from zero
  initial data. This yields a unique solution on $(0,1)$. It has the
  claimed regularity: the heat equation gives $\xi_t\in L^2(0,1;H^1(\Om)')$, and
  the curing equation gives $\zeta_t\in L^1(0,1;L^{q_*}(\Om))$.
  
  \emph{Step II: Estimate for general forcing.}
  Let $(\xi,\zeta)$ be this solution and set
  \[
   N=\|F\|_{L^2(0,1;H^1(\Om)')}+\|G\|_{L^1(0,1;L^{q_*}(\Om))}.
  \]
  Applying
  \eqref{eq:linodebound} on $(0,t)$ with $\widehat\xi=\xi$ and
  $\zeta_s=0$, we obtain
  \begin{equation}\label{eq:linzeta}
   \|\zeta(t)\|_{L^{q_*}(\Om)}
   \le C\bigl(\|\xi\|_{L^2(0,t;H^1(\Om))}+N\bigr).
  \end{equation}
  We test the heat equation with $\xi$. Since $h,h_m\ge0$, H\"older's and
  Young's inequalities yield
  \[
   \frac c2\frac{\mathrm d}{\mathrm dt}\|\xi\|_{L^2(\Om)}^2
   +\frac{\tau_{\min}k_{\min}}2\|\nabla\xi\|_{L^2(\Om)}^2
   \le C\bigl(\|\xi\|_{L^2(\Om)}^2+\|F\|_{H^1(\Om)'}^2
   +\rho\,\|\zeta\|_{L^{q_*}(\Om)}^2\bigr),
  \]
  where $\rho(t)=1+\|\nabla\theta(t)\|_{L^{p_*}(\Om)}^2$. By
  \eqref{eq:W1p}, $\rho\in L^1(0,1)$. Set
  \[
   E(t)=\|\xi(t)\|_{L^2(\Om)}^2+\int_0^t\|\xi(\varrho)\|_{H^1(\Om)}^2\,\dd\varrho.
  \]
  By \eqref{eq:linzeta}, $\|\zeta(t)\|_{L^{q_*}(\Om)}^2\le C(E(t)+N^2)$. We
  integrate the energy estimate over $(0,t)$, using $\xi(0)=0$, and add
  $\int_0^t\|\xi\|_{L^2(\Om)}^2\,\dd\varrho$ to both sides. Since $\rho\ge1$, this
  gives
  \[
   E(t)\le CN^2+C\int_0^t\rho(\varrho)E(\varrho)\,\dd\varrho.
  \]
  Gronwall's inequality yields $E(t)\le CN^2$ for all $t\in[0,1]$. Together
  with \eqref{eq:linzeta}, this proves \eqref{eq:linestforced}.
  
  \emph{Step III: Estimate for the linearized system.}
  Let $F_{\eta,\sigma}$ denote the sum of all terms on the right-hand side
  of \eqref{eq:linheat} that do not contain $\xi$ or $\zeta$. The system
  \eqref{eq:linode}--\eqref{eq:linheat} is the general system with
  $F=F_{\eta,\sigma}$ and $G=\sigma f(\alpha,\theta)$. Since
  $\theta\in L^\infty(0,1;H^1(\Om))$, and $f(\alpha,\theta)$, $k(\alpha)$ and $h$
  are bounded, the trace inequality and the embedding
  $H^1(0,1)\hookrightarrow C([0,1])$ yield
  \[
   \|F_{\eta,\sigma}\|_{L^2(0,1;H^1(\Om)')}+\|G\|_{L^1(0,1;L^{q_*}(\Om))}
   \le C\bigl(\|\eta\|_{H^1(0,1)}+|\sigma|\bigr).
  \]
  The bound on $\xi$ in \eqref{eq:linest} thus follows from
  \eqref{eq:linestforced}. For the bound on $\zeta$, let $1\le r<\infty$.
  Since $G=\sigma f(\alpha,\theta)$ is bounded, the argument for
  \eqref{eq:linodebound} also applies with $r$ instead of $q_*$. Using
  $\zeta(0)=0$, the embedding $H^1(\Om)\hookrightarrow L^r(\Om)$, and the
  Cauchy--Schwarz inequality in time, we obtain
  \[
   \|\zeta\|_{L^\infty(0,1;L^r(\Om))}
   \le C_r\bigl(\|\xi\|_{L^2(0,1;H^1(\Om))}+|\sigma|\bigr)
   \le C_r\bigl(\|\eta\|_{H^1(0,1)}+|\sigma|\bigr).
  \]
  This completes the proof of \eqref{eq:linest}.
\end{proof}

\begin{theorem}[Admissible directional differentiability]\label{thm:gateaux}
Under assumptions \assref{ass:geometry}--\assref{ass:controls}, let
$(h,\tau),(\widehat h,\widehat\tau)\in\mathcal U_{\rm ad}$ and set
$(\eta,\sigma)=(\widehat h-h,\widehat\tau-\tau)$. Then
\begin{equation}\label{eq:gateaux}
 \frac{S(h+\varepsilon\eta,\tau+\varepsilon\sigma)-S(h,\tau)}{\varepsilon}
 \longrightarrow(\xi,\zeta)
\end{equation}
strongly in $\bigl(L^\infty(0,1;L^2(\Om))\cap L^2(0,1;H^1(\Om))\bigr)\times
L^\infty(0,1;L^{q_*}(\Om))$ as $\varepsilon\downarrow0$. Here, $q_*$ is
the exponent from Proposition~\ref{prop:linear}, and $(\xi,\zeta)$ is the
solution of \eqref{eq:linode}--\eqref{eq:linheat} with zero initial data.
Thus $S$ is directionally differentiable along admissible segments. At
interior points of $\mathcal U_{\rm ad}$ in $H^1(0,1)\times\R$, it is
G\^ateaux differentiable with derivative $(\eta,\sigma)\mapsto(\xi,\zeta)$.
\end{theorem}
\begin{proof}

  For $\varepsilon\in(0,1]$ set $h_\varepsilon=h+\varepsilon\eta$,
  $\tau_\varepsilon=\tau+\varepsilon\sigma$ and
  $(\theta_\varepsilon,\alpha_\varepsilon)=S(h_\varepsilon,\tau_\varepsilon)$,
  as well as $w_\varepsilon=\theta_\varepsilon-\theta$ and
  $z_\varepsilon=\alpha_\varepsilon-\alpha$. Choose $M>0$ with
  $M\ge\max\{\|h\|_{H^1(0,1)},\|\widehat h\|_{H^1(0,1)}\}$. By convexity,
  $(h_\varepsilon,\tau_\varepsilon)\in\mathcal U_{\rm ad}$ and
  $\|h_\varepsilon\|_{H^1(0,1)}\le M$. Throughout the proof, $C$ may
  depend on $(h,\tau)$ and $(\widehat h,\widehat\tau)$, but not on $\varepsilon$.
  Theorem~\ref{thm:stability} gives, for every finite $r\ge1$,
  \begin{equation}\label{eq:gateauxstab}
   \|w_\varepsilon\|_{L^\infty(0,1;L^2(\Om))\cap L^2(0,1;H^1(\Om))}
   +\|z_\varepsilon\|_{L^\infty(0,1;L^r(\Om))}\le C_r\varepsilon.
  \end{equation}
  
  \emph{Step I: The equations for the differences.}
  We have to show that
  \[
   \bar w_\varepsilon=\theta_\varepsilon-\theta-\varepsilon\xi
   \qquad\text{and}\qquad
   \bar z_\varepsilon=\alpha_\varepsilon-\alpha-\varepsilon\zeta
  \]
  are of order $o(\varepsilon)$. 
  To derive equations for the differences, we subtract the curing equation for $\alpha$ and
  $\varepsilon$ times \eqref{eq:linode} from the curing equation for
  $\alpha_\varepsilon$. Likewise, we subtract the weak heat equation for
  $\theta$ and $\varepsilon$ times \eqref{eq:linheat} from the weak heat
  equation for $\theta_\varepsilon$. In the resulting equations, we
  replace $\varepsilon\xi$ by $w_\varepsilon-\bar w_\varepsilon$ and
  $\varepsilon\zeta$ by $z_\varepsilon-\bar z_\varepsilon$. 
  This gives the system
  $\bar w_\varepsilon(0)=0$, $\bar z_\varepsilon(0)=0$,
  \begin{align*}
   \partial_t\bar z_\varepsilon
   ={}&\tau\bigl(\dfalpha\,\bar z_\varepsilon
   +\dftheta\,\bar w_\varepsilon\bigr)+G_\varepsilon
   \qquad\text{a.e. in }Q,\\
   c\dual{\partial_t\bar w_\varepsilon}{v}
   +\tau\mathbf a_{\alpha,h}(t;\bar w_\varepsilon,v)
   ={}&-\tau\delta k\int_\Om\bar z_\varepsilon\nabla\theta\cdot\nabla v\,\dd x\\
   &+\tau\ell\int_\Om\bigl(\dfalpha\,\bar z_\varepsilon
   +\dftheta\,\bar w_\varepsilon\bigr)v\,\dd x+\dual{F_\varepsilon}{v}
  \end{align*}
  for all $v\in H^1(\Om)$ and almost every $t\in(0,1)$. This is the system in
  Proposition~\ref{prop:linear} with the forcing terms
  \begin{align*}
   G_\varepsilon={}&\tau R_f+\varepsilon\sigma
   \bigl(f(\alpha_\varepsilon,\theta_\varepsilon)-f(\alpha,\theta)\bigr),\\
   \dual{F_\varepsilon}{v}={}
   &-\tau_\varepsilon\,\delta k\int_\Om
   z_\varepsilon\nabla w_\varepsilon\cdot\nabla v\,\dd x
   +\ell\int_\Om G_\varepsilon v\,\dd x
   -\varepsilon\sigma\int_\Om\bigl(k(\alpha)\nabla w_\varepsilon
   +\delta k\,z_\varepsilon\nabla\theta\bigr)\cdot\nabla v\,\dd x\\
   &-\int_{\Gamma_b}\bigl((\tau_\varepsilon h_\varepsilon-\tau h)w_\varepsilon
   +\varepsilon^2\sigma\eta(\theta-\theta_b)\bigr)v\,\dd S
   -\varepsilon\sigma h_m\int_{\Gamma_m}w_\varepsilon v\,\dd S,
  \end{align*}
  where
  \(
   R_f=f(\alpha_\varepsilon,\theta_\varepsilon)-f(\alpha,\theta)
   -\dfalpha\,z_\varepsilon-\dftheta\,w_\varepsilon
  \)
  is the Taylor remainder of $f$. In the derivation, we used that $k$ is
  affine, which gives
  \(
   k(\alpha_\varepsilon)-k(\alpha)
   = \delta k\,z_\varepsilon
  \)
  and that $\tau_\varepsilon h_\varepsilon-\tau h
  =\varepsilon(\tau\eta+\sigma h)+\varepsilon^2\sigma\eta$.
  
  \emph{Step II: Estimate of $G_\varepsilon$.}
  By Lemma~\ref{lem:ode}, $\alpha$ and $\alpha_\varepsilon$ take values in
  $[\alpha_{\min},1-\delta_0]$. Since the second derivatives of $f$ are bounded
  on the convex set $[\alpha_{\min},1-\delta_0]\times\R$, Taylor's theorem gives
  \[
   |R_f|\le C\bigl(|z_\varepsilon|^2+|w_\varepsilon|^2\bigr).
  \]
  By $H^1(\Om)\hookrightarrow L^{2q_*}(\Om)$ and \eqref{eq:gateauxstab},
  \[
   \|R_f\|_{L^1(0,1;L^{q_*}(\Om))}
   \le C\bigl(\|z_\varepsilon\|_{L^\infty(0,1;L^{2q_*}(\Om))}^2
   +\|w_\varepsilon\|_{L^2(0,1;H^1(\Om))}^2\bigr)
   \le C\varepsilon^2 .
  \]
  The interpolation estimate
  \[
   \|w_\varepsilon\|_{L^4(Q)}^4
   \le C\|w_\varepsilon\|_{L^\infty(0,1;L^2(\Om))}^2
   \|w_\varepsilon\|_{L^2(0,1;H^1(\Om))}^2
  \]
  and \eqref{eq:gateauxstab} with $r=4$ also give
  $\|R_f\|_{L^2(Q)}\le C\varepsilon^2$. By \eqref{eq:flip} and
  \eqref{eq:gateauxstab}, the second term in $G_\varepsilon$ is bounded by
  $C\varepsilon^2$ in both norms. Hence
  \[
   \|G_\varepsilon\|_{L^1(0,1;L^{q_*}(\Om))}
   +\|G_\varepsilon\|_{L^2(Q)}\le C\varepsilon^2 .
  \]
  
  \emph{Step III: Estimate of $F_\varepsilon$.}
  Choose $2<p<p_*$, set $q=2p/(p-2)$, and let $\lambda\in(0,1)$ satisfy
  $1/p=\lambda/2+(1-\lambda)/p_*$. By \eqref{eq:W1p},
  $\nabla w_\varepsilon$ is bounded in $L^2(0,1;L^{p_*}(\Om))$ uniformly in
  $\varepsilon$. Interpolation and \eqref{eq:gateauxstab} yield
  \[
   \|\nabla w_\varepsilon\|_{L^2(0,1;L^p(\Om))}
   \le\|\nabla w_\varepsilon\|_{L^2(Q)}^\lambda
   \|\nabla w_\varepsilon\|_{L^2(0,1;L^{p_*}(\Om))}^{1-\lambda}
   \le C\varepsilon^\lambda .
  \]
  By H\"older's inequality and \eqref{eq:gateauxstab} with $r=q$,
  \[
   \|z_\varepsilon\nabla w_\varepsilon\|_{L^2(Q)}
   \le\|z_\varepsilon\|_{L^\infty(0,1;L^q(\Om))}
   \|\nabla w_\varepsilon\|_{L^2(0,1;L^p(\Om))}
   \le C\varepsilon^{1+\lambda}.
  \]
  The remaining terms are of order $\varepsilon^2$ in $L^2(0,1;H^1(\Om)')$. The
  term containing $G_\varepsilon$ is covered by Step~II. For the remaining
  volume terms, we use \eqref{eq:gateauxstab} and
  \[
   \|z_\varepsilon\nabla\theta\|_{L^2(Q)}
   \le\|z_\varepsilon\|_{L^\infty(0,1;L^{q_*}(\Om))}
   \|\nabla\theta\|_{L^2(0,1;L^{p_*}(\Om))}\le C\varepsilon .
  \]
  For the boundary terms, we use the trace inequality,
  \eqref{eq:gateauxstab}, $\theta\in L^2(0,1;H^1(\Om))$, and
  $\|\tau_\varepsilon h_\varepsilon-\tau h\|_{C([0,1])}\le C\varepsilon$,
  which follows from $H^1(0,1)\hookrightarrow C([0,1])$. Therefore,
  \[
   \|F_\varepsilon\|_{L^2(0,1;H^1(\Om)')}
   \le C(\varepsilon^{1+\lambda}+\varepsilon^2)
   \le C\varepsilon^{1+\lambda}.
  \]
  
  \emph{Step IV: Conclusion.}
  Applying \eqref{eq:linestforced} with $F=F_\varepsilon$ and
  $G=G_\varepsilon$, we obtain
  \[
   \|\bar w_\varepsilon\|_{L^\infty(0,1;L^2(\Om))\cap L^2(0,1;H^1(\Om))}
   +\|\bar z_\varepsilon\|_{L^\infty(0,1;L^{q_*}(\Om))}
   \le C\varepsilon^{1+\lambda}.
  \]
  Dividing by $\varepsilon$ and letting $\varepsilon\downarrow0$ proves
  \eqref{eq:gateaux}.
  
  Finally, let $(h,\tau)$ be an interior point of $\mathcal U_{\rm ad}$ in
  $H^1(0,1)\times\R$. For every $(\eta,\sigma)\in H^1(0,1)\times\R$, we
  have $(h\pm\kappa\eta,\tau\pm\kappa\sigma)\in\mathcal U_{\rm ad}$ for sufficiently
  small $\kappa>0$. Applying the result to the directions
  $\pm\kappa(\eta,\sigma)$ and using the linearity of
  \eqref{eq:linode}--\eqref{eq:linheat} gives the two-sided directional
  derivative $(\xi,\zeta)$. It depends linearly on $(\eta,\sigma)$, and it
  is bounded by \eqref{eq:linest}. Hence it is the G\^ateaux derivative.
\end{proof}

\subsection{The adjoint system}
Fix an admissible control $(h,\tau)\in\mathcal U_{\rm ad}$ and its associated
state $(\theta,\alpha)=S(h,\tau)$.
To derive equations for the adjoint temperature, denoted by $p$, and the adjoint state of curing, denoted by $q$, we introduce the Lagrangian in weak form
\begin{align*}
\mathcal L(\theta,\alpha,h,\tau,p,q)
={}&J(\theta,\alpha,h,\tau)\\
&+\int_0^1\Big[-c\langle\theta_t,p\rangle_{H^1(\Omega)',H^1(\Omega)}
-\tau\int_\Omega k(\alpha)\nabla\theta\cdot\nabla p\,\dd x\\
&\qquad-\tau\int_{\Gamma_b}h(\theta-\theta_b)p\,\dd S
-\tau h_m\int_{\Gamma_m}(\theta-\theta_m)p\,\dd S
+\tau\ell\int_\Omega f(\alpha,\theta)p\,\dd x\\
&\qquad+\int_\Omega\big(\tau f(\alpha,\theta)-\alpha_t\big)q\,\dd x
\Big]\,\dd t.
\end{align*}
Here the residuals are taken with the sign ``right-hand side minus
left-hand side''. The Lagrangian is first understood formally for smooth
variables; the pairings used below are justified by the regularity estimates
in the proof of Theorem~\ref{thm:adj}.

Variations in $\theta$ and $\alpha$ with zero initial values, followed by
integration by parts in time and space, give the backward adjoint system
\begin{align}
 -cp_t-\tau\operatorname{div}(k(\alpha)\nabla p)
 &=\tau\dftheta\,(\ell p+q),\label{eq:adjheat}\\
 -q_t&=\tau\dfalpha\,(\ell p+q)-\tau\delta k\nabla\theta\cdot\nabla p,\label{eq:adjode}
\end{align}
with terminal conditions
\begin{equation}\label{eq:adjterminal}
 p(\cdot,1)=0,\qquad q(\cdot,1)=\mu_1(\alpha(\cdot,1)-\alpha^d),
\end{equation}
and homogeneous Robin boundary conditions
\begin{align*}
 k(\alpha)\partial_np+hp&=0&&\text{on }\Gamma_b\times(0,1),\\
 k(\alpha)\partial_np+h_mp&=0&&\text{on }\Gamma_m\times(0,1),\\
 k(\alpha)\partial_np&=0&&\text{on }\Gamma_N\times(0,1).
\end{align*}
In particular, the heat adjoint has no tracking source term, since the
objective \eqref{eq:J} contains no thermal tracking term.

Choose the exponent $p_*>2$ supplied by the higher spatial regularity
result and set
\begin{equation}\label{eq:r}
 \frac1r=\frac12+\frac1{p_*},\qquad
 q_*=r'=\frac{2p_*}{p_*-2}.
\end{equation}
\begin{theorem}[Adjoint existence and uniqueness]\label{thm:adj}
Assume \assref{ass:geometry}--\assref{ass:objective} and let
$(h,\tau)\in\mathcal U_{\rm ad}$.
Then \eqref{eq:adjheat}--\eqref{eq:adjterminal}, together with the
homogeneous adjoint boundary conditions, admits a unique weak solution
$(p,q)$ satisfying
\begin{equation}\label{eq:adjspace}
\begin{aligned}
 p&\in L^\infty(0,1;L^2(\Omega))\cap L^2(0,1;H^1(\Omega)), \quad 
 p_t\in L^2(0,1;H^1(\Omega)'),\\
 q&\in W^{1,1}(0,1;L^r(\Omega)).
\end{aligned}
\end{equation}
Moreover, there is a constant $C>0$, depending on $(h,\tau)$, the
corresponding state and $\mu_1$, such that
\begin{equation}\label{eq:adjbound}
 \|p\|_{L^\infty(0,1;L^2(\Omega))}
 +\|p\|_{L^2(0,1;H^1(\Omega))}
 +\|q\|_{L^\infty(0,1;L^r(\Omega))}
 \le C\|\alpha(\cdot,1)-\alpha^d\|_{L^r(\Omega)}.
\end{equation}
\end{theorem}
\begin{proof}
Since $1<r<2$ and $\Omega$ is bounded, the terminal datum
$q(\cdot,1)=\mu_1(\alpha(\cdot,1)-\alpha^d)$ belongs to $L^r(\Omega)$.
In two spatial dimensions the continuous embedding
$H^1(\Omega)\hookrightarrow L^{q_*}(\Omega)$ implies, by duality,
$L^r(\Omega)\hookrightarrow H^1(\Omega)'$.

As in the proof of Proposition~\ref{prop:linear}, we use a fixed-point
argument on short intervals: for a given $\widehat p$, we first solve the
adjoint curing equation and then the adjoint heat equation.

Let $I=(t_0,t_1)\subset(0,1)$, and let $\bar p\in L^2(\Om)$ and
$\bar q\in L^r(\Om)$ be given terminal values at time $t_1$. For
$\widehat p\in L^2(I;H^1(\Om))$, let $q$ solve \eqref{eq:adjode} on $I$ with
$p$ replaced by $\widehat p$ and with $q(t_1)=\bar q$. For a.e.\
$x\in\Om$, the variation-of-constants formula gives
\[
\begin{aligned}
 q(t)={}&\exp\Bigl(\tau\int_t^{t_1}\dfalpha\,\dd u\Bigr)\bar q\\
 &+\tau\int_t^{t_1}\exp\Bigl(\tau\int_t^{s}\dfalpha \,\dd u\Bigr)
 \bigl(\ell\dfalpha\,\widehat p-\delta k\nabla\theta\cdot\nabla\widehat p\bigr)\,\dd s.
\end{aligned}
\]
Since $\dfalpha$ is bounded, the exponential factors are bounded
uniformly in $t,s\in\overline I$. Minkowski's integral inequality, H\"older's inequality with
$1/r=1/2+1/p_*$, and the Cauchy--Schwarz inequality in time show that
$q\in C(\overline I;L^r(\Om))$. Moreover, for $\widehat p_1,\widehat p_2$
with corresponding $q_1,q_2$, they give
\begin{equation}\label{eq:qdiff}
 \|q_1-q_2\|_{L^\infty(I;L^r(\Om))}
 \le C\bigl(|I|^{1/2}+\|\nabla\theta\|_{L^2(I;L^{p_*}(\Om))}\bigr)
 \|\widehat p_1-\widehat p_2\|_{L^2(I;H^1(\Om))}.
\end{equation}
Next, let $p$ solve the adjoint heat equation \eqref{eq:adjheat} on $I$
with this $q$ and with $p(t_1)=\bar p$. Since
$L^r(\Om)\hookrightarrow H^1(\Om)'$, the source $\dftheta\,q$ lies in
$L^2(I;H^1(\Om)')$. After the time reversal $t\mapsto t_0+t_1-t$,
\cite[Chap.~3, Thm.~4.1]{LionsMagenes} gives a unique solution
$p\in L^2(I;H^1(\Om))\cap H^1(I;H^1(\Om)')\hookrightarrow C(\overline I;L^2(\Om))$. This
defines a map $\Psi:L^2(I;H^1(\Om))\to L^2(I;H^1(\Om))$, $\Psi(\widehat p)=p$, whose
fixed points are exactly the solutions of the adjoint system on $I$.
Testing the difference of two heat equations with $p_1-p_2$ and using
Young's and Gronwall's inequalities, we obtain
\begin{equation}\label{eq:pdiff}
 \|p_1-p_2\|_{L^2(I;H^1(\Om))}
 \le C|I|^{1/2}\|q_1-q_2\|_{L^\infty(I;L^r(\Om))}.
\end{equation}
Combining \eqref{eq:qdiff} and \eqref{eq:pdiff} and using \eqref{eq:W1p},
we obtain
\[
 \|\Psi(\widehat p_1)-\Psi(\widehat p_2)\|_{L^2(I;H^1(\Om))}
 \le C|I|^{1/2}\|\widehat p_1-\widehat p_2\|_{L^2(I;H^1(\Om))}.
\]
Thus $\Psi$ is a contraction if $|I|$ is sufficiently small. The required
length depends neither on $t_1$ nor on the terminal values. Hence we can
partition $(0,1)$ into finitely many intervals of equal length and apply
Banach's fixed-point theorem successively, going backward from $t=1$.
Since $p$ and $q$ are continuous in time, we can restart on each new
interval. This proves existence and uniqueness on $(0,1)$.

Testing the adjoint heat equation with $p$, bounding $q$ by the
variation-of-constants formula with $\widehat p=p$, and applying
Gronwall's inequality backward from $t=1$ give \eqref{eq:adjbound}.

It remains to verify the regularity of the time derivatives. By
H\"older's inequality and \eqref{eq:W1p},
\[
 \|\nabla\theta\cdot\nabla p\|_{L^1(0,1;L^r(\Omega))}
 \le \|\nabla\theta\|_{L^2(0,1;L^{p_*}(\Omega))}
 \|\nabla p\|_{L^2(0,1;L^2(\Omega))}.
\]
Since $\dfalpha$ is bounded, $p\in L^2(0,1;H^1(\Om))$ and
$q\in L^\infty(0,1;L^r(\Omega))$, the adjoint curing equation
\eqref{eq:adjode} gives $q_t\in L^1(0,1;L^r(\Omega))$. Since
$L^r(\Omega)\hookrightarrow H^1(\Om)'$, the source $\dftheta\,(\ell p+q)$
belongs to $L^2(0,1;H^1(\Om)')$, and the adjoint heat equation gives
$p_t\in L^2(0,1;H^1(\Om)')$.
Consequently, $p\in C([0,1];L^2(\Omega))$ and
$q\in C([0,1];L^r(\Omega))$.
\end{proof}

\subsection{First-order optimality}
Let $j:\mathcal U_{\rm ad}\to\mathbb R$ denote the reduced cost functional,
\[
 j(h,\tau)=J(S(h,\tau),h,\tau).
\]
Suppose that $(\widetilde h,\widetilde\tau)\in\mathcal U_{\rm ad}$ is a local
minimizer and let $(\widetilde\theta,\widetilde\alpha)=
S(\widetilde h,\widetilde\tau)$. Since $\mathcal U_{\rm ad}$ is convex,
Theorem~\ref{thm:gateaux} and the chain rule yield the variational
inequality
\begin{equation}\label{eq:VIreduced}
 j'(\widetilde h,\widetilde\tau)
 [h-\widetilde h,\tau-\widetilde\tau]\ge0
 \qquad\text{for all }(h,\tau)\in\mathcal U_{\rm ad}.
\end{equation}
Indeed, the segment joining $(\widetilde h,\widetilde\tau)$ to any
$(h,\tau)\in\mathcal U_{\rm ad}$ is admissible, and the right derivative
of $j$ along this segment at its minimum is nonnegative.

Let $(h,\tau),(\widehat h,\widehat\tau)\in\mathcal U_{\rm ad}$ and set
$(\eta,\sigma)=(\widehat h,\widehat\tau)-(h,\tau)$. We write
$j'(h,\tau)[\eta,\sigma]$ for the right derivative of $j$ at $(h,\tau)$
in the direction $(\eta,\sigma)$. Let $(\theta,\alpha)=S(h,\tau)$ and let
$(\xi,\zeta)$ solve the linearized equations \eqref{eq:linode}--\eqref{eq:linheat}. Since the
curing variables and $\zeta$ belong to $C([0,1];L^{q_*}(\Om))$ and
$q_*>2$, Theorem~\ref{thm:gateaux} implies that the difference quotients
of $\alpha(\cdot,1)$ converge to $\zeta(\cdot,1)$ in $L^2(\Om)$.
Differentiating the cost functional \eqref{eq:J} by the chain rule thus
gives
\begin{align}\label{eq:reduced-chain}
 j'(h,\tau)[\eta,\sigma]
 ={}&\mu_1\int_\Omega(\alpha(\cdot,1)-\alpha^d)\zeta(\cdot,1)\,\dd x
 +\tau\mu_2\int_0^1(h\eta+h'\eta')\,\dd t\nonumber\\
 &+\sigma\left(1+\frac{\mu_2}{2}
 \int_0^1(h^2+|h'|^2)\,\dd t\right).
\end{align}
We now eliminate the linearized state from \eqref{eq:reduced-chain}
by means of the adjoint system.
Let $(p,q)$ be the solution of the adjoint system from
Theorem~\ref{thm:adj} for the control $(h,\tau)$ and its state
$(\theta,\alpha)$. Testing the linearized heat and curing equations
with $p$ and $q$, respectively, and the adjoint equations with $\xi$
and $\zeta$, respectively, cancels the terms containing the linearized
state. These tests are justified. All terms are integrable by
\eqref{eq:adjspace}, Proposition~\ref{prop:linear}, H\"older's
inequality with \eqref{eq:W1p}, and the trace theorem. Moreover,
since $\xi(0)=0$, $p(1)=0$ and $\zeta(0)=0$, the product rules give
\[
 \int_0^1\bigl(\dual{\xi_t}{p}+\dual{p_t}{\xi}\bigr)\,\dd t=0,
 \qquad
 \int_0^1\!\!\int_\Om(\zeta_t q+q_t\zeta)\,\dd x\,\dd t
 =\int_\Om\zeta(\cdot,1)q(\cdot,1)\,\dd x.
\]
Writing $F_{\eta,\sigma}$ for the terms on the right-hand side
of \eqref{eq:linheat} that do not contain $\xi$ or $\zeta$,
we obtain the adjoint identity
\begin{equation}\label{eq:identity}
 \mu_1\int_\Omega(\alpha(\cdot,1)-\alpha^d)
 \zeta(\cdot,1)\,\dd x
 =\int_0^1\langle F_{\eta,\sigma}(t),p(t)\rangle_{H^1(\Omega)',H^1(\Omega)}\,\dd t
 +\sigma\int_0^1\int_\Omega f(\alpha,\theta)q\,\dd x\,\dd t.
\end{equation}
Substituting the explicit forcing $F_{\eta,\sigma}$ from \eqref{eq:linheat} into
\eqref{eq:identity} and then into \eqref{eq:reduced-chain}, we define
\begin{equation}\label{eq:B}
 B(t)=\int_{\Gamma_b}(\theta(t)-\theta_b)p(t)\,\dd S
\end{equation}
and
\begin{align}\label{eq:Gtau}
 G_\tau={}&1+\frac{\mu_2}{2}\int_0^1(h^2+|h'|^2)\,\dd t
 -\int_0^1\int_\Omega k(\alpha)\nabla\theta\cdot\nabla p\,\dd x\,\dd t\nonumber\\
 &-\int_0^1\int_{\Gamma_b}h(\theta-\theta_b)p\,\dd S\,\dd t
 -h_m\int_0^1\int_{\Gamma_m}(\theta-\theta_m)p\,\dd S\,\dd t\nonumber\\
 &+\int_0^1\int_\Omega f(\alpha,\theta)(\ell p+q)\,\dd x\,\dd t.
\end{align}
Consequently, the derivative of the reduced cost functional is
\begin{equation}\label{eq:reduced}
 j'(h,\tau)[\eta,\sigma]
 =\tau\left[\mu_2\int_0^1(h\eta+h'\eta')\,\dd t
 -\int_0^1B(t)\eta(t)\,\dd t\right]+\sigma G_\tau.
\end{equation}
Evaluating \eqref{eq:reduced} at the optimal pair and inserting it
into \eqref{eq:VIreduced} gives the first-order optimality conditions.
We summarize the result, together with the state and adjoint equations,
in the following theorem.

\begin{theorem}[First-order necessary optimality conditions]\label{thm:KKT}
Assume \assref{ass:geometry}--\assref{ass:objective}. Let
$(\widetilde h,\widetilde\tau)\in\mathcal U_{\rm ad}$ be a local
minimizer of $(\mathsf P)$ with respect to the norm of
$H^1(0,1)\times\R$, with associated state
$(\widetilde\theta,\widetilde\alpha)=S(\widetilde h,\widetilde\tau)$.
Then there exists a unique adjoint pair $(\widetilde p,\widetilde q)$
with the regularity \eqref{eq:adjspace}, satisfying the adjoint system
\eqref{eq:adjheat}--\eqref{eq:adjterminal} and its boundary conditions,
with all coefficients evaluated at the optimal state and control.
Moreover, the following variational inequality holds for every
$(h,\tau)\in\mathcal U_{\rm ad}$:
\begin{align}\label{eq:VIjoint}
 &\widetilde\tau\left[\mu_2\int_0^1
 \bigl(\widetilde h(h-\widetilde h)
 +\widetilde h'(h-\widetilde h)'\bigr)\,\dd t
 -\int_0^1\widetilde B(t)(h-\widetilde h)(t)\,\dd t\right]
+\widetilde G_\tau(\tau-\widetilde\tau)\ge0,
\end{align}
where $\widetilde B$ and $\widetilde G_\tau$ are given by
\eqref{eq:B} and \eqref{eq:Gtau} at the optimal variables.
Equivalently, the control satisfies
\begin{equation}\label{eq:VIh}
 \mu_2\int_0^1\bigl[\widetilde h(h-\widetilde h)
 +\widetilde h'(h-\widetilde h)'\bigr] \,\dd t
 \ge\int_0^1\widetilde B(t)(h-\widetilde h)(t)\,\dd t
\end{equation}
for every $h\in H^1(0,1)$ with $0\le h\le H_{\max}$ almost everywhere,
and the optimal final time satisfies
\begin{equation}\label{eq:VItau}
 \widetilde G_\tau(\tau-\widetilde\tau)\ge0
 \qquad\text{for every }\tau\in[\tau_{\min},\tau_{\max}].
\end{equation}
In particular, $\widetilde G_\tau=0$ if
$\tau_{\min}<\widetilde\tau<\tau_{\max}$,
$\widetilde G_\tau\ge0$ if $\widetilde\tau=\tau_{\min}$, and
$\widetilde G_\tau\le0$ if $\widetilde\tau=\tau_{\max}$.
\end{theorem}
\begin{proof}
Theorem~\ref{thm:adj} gives the unique adjoint pair.
By the convexity argument leading to \eqref{eq:VIreduced},
local optimality implies nonnegativity of the reduced directional
derivative in every admissible direction. Formula \eqref{eq:reduced}
then yields \eqref{eq:VIjoint}. Setting $\tau=\widetilde\tau$
and dividing by $\widetilde\tau>0$ gives \eqref{eq:VIh}; setting
$h=\widetilde h$ gives \eqref{eq:VItau}.
Conversely, multiplying \eqref{eq:VIh} by $\widetilde\tau$ and adding
\eqref{eq:VItau} gives \eqref{eq:VIjoint}.
The stated sign conditions
follow by choosing final-time variations of the appropriate sign.
\end{proof}

\section{Numerics}\label{sec:numerics}

\subsection{Model data}\label{subsec:model-data}
For numerical experiments, we use a representative parameter set for a carbon-black-filled tire compound. The values should be understood as a literature-based test case rather than as an identification of one particular commercial tire formulation, since thermal and kinetic properties depend strongly on polymer blend, filler system, and cure package.

The baseline material parameters are listed in Table~\ref{tab:baseline-parameters}.
\begin{table}[htbp]
\centering
\caption{Baseline material parameters.}
\label{tab:baseline-parameters}
\begin{tabular}{lll}
\hline
Parameter & Baseline value & Unit \\
\hline
Density $\rho$ & $1100$ & $\mathrm{kg\,m^{-3}}$ \\
Specific heat $c_p$ & $1800$ & $\mathrm{J\,kg^{-1}K^{-1}}$ \\
Reaction heat $L$ & $1.3\times10^4$ & $\mathrm{J\,kg^{-1}}$ \\
Pre-exponential factor $A_0$ & $1.0\times10^8$ & $\mathrm{s^{-1}}$ \\
Activation energy $E$ & $85\times10^3$ & $\mathrm{J\,mol^{-1}}$ \\
Cure exponent $m$ & $0.5$ & -- \\
Cure exponent $n$ & $1.0$ & -- \\
Initial cure $\alpha_0$ & $0.001$ & -- \\
\hline
\end{tabular}
\end{table}
Values reported for tire and tire-like rubber compounds vary; for example, vulcanization simulations for a carbon-black-filled NR/SBR compound use thermal properties $c_p=1.82\times10^3\,\mathrm{J\,kg^{-1}K^{-1}}$, $\rho=1020\,\mathrm{kg\,m^{-3}}$, and $k=0.28\,\mathrm{W\,m^{-1}K^{-1}}$, 
while SBR data used in tire-rubber thermal modeling give approximately $c_p=2.0\times10^3\,\mathrm{J\,kg^{-1}K^{-1}}$, $\rho=940\,\mathrm{kg\,m^{-3}}$, and $k=0.2\,\mathrm{W\,m^{-1}K^{-1}}$ \cite{Lubura2023,Devulcanization2021}. 
The baseline values in Table~\ref{tab:baseline-parameters} therefore provide a representative scale for numerical tests and should later be replaced by measurements for the compound under consideration.

In this section, the temperature variable $\theta$ is measured in degrees Celsius (${}^\circ\mathrm{C}$). Whenever absolute temperature is required in an Arrhenius factor, we use $\theta+273.15$ in kelvin.

Experimental investigations indicate that the thermal conductivity of rubber can change appreciably with the state of cure; see Cheheb et al.~\cite{Cheheb2012}. By contrast, the temperature dependence has been found to be small for certain rubber formulations, although the literature does not establish this as a universal property. We therefore neglect the explicit temperature dependence in the present numerical test case and retain the cure-dependent conductivity assumed in the analysis:
\begin{equation}
 k(\alpha)=k_c\alpha+k_u(1-\alpha)=k_u+\delta k\,\alpha,\qquad \delta k=k_c-k_u,
 \label{eq:k-interpolation}
\end{equation}
where $k_u$ and $k_c$ are the thermal conductivities of the uncured and fully cured compound. As representative illustrative values, we choose
\begin{equation}
 k_u=0.38\ \mathrm{W\,m^{-1}K^{-1}},\qquad
 k_c=0.50\ \mathrm{W\,m^{-1}K^{-1}}.
 \label{eq:k-test}
\end{equation}
These values are not claimed to be a measured pair for one particular formulation; they should be replaced by compound-specific data when available. For $0\le\alpha\le1$, the conductivity is uniformly positive and bounded, with
\begin{equation}
 0.38\le k(\alpha)\le0.50,
 \qquad k'(\alpha)=\delta k=0.12\ \mathrm{W\,m^{-1}K^{-1}}.
\end{equation}
In particular, $k$ is independent of $\theta$, in agreement with the constitutive assumption employed in the state and adjoint analysis. The more general temperature- and cure-dependent interpolation can be considered in future numerical studies, but would require corresponding changes to the analytical framework.

\begin{figure}[htbp]
  \centering
  \includegraphics[width=0.72\textwidth]{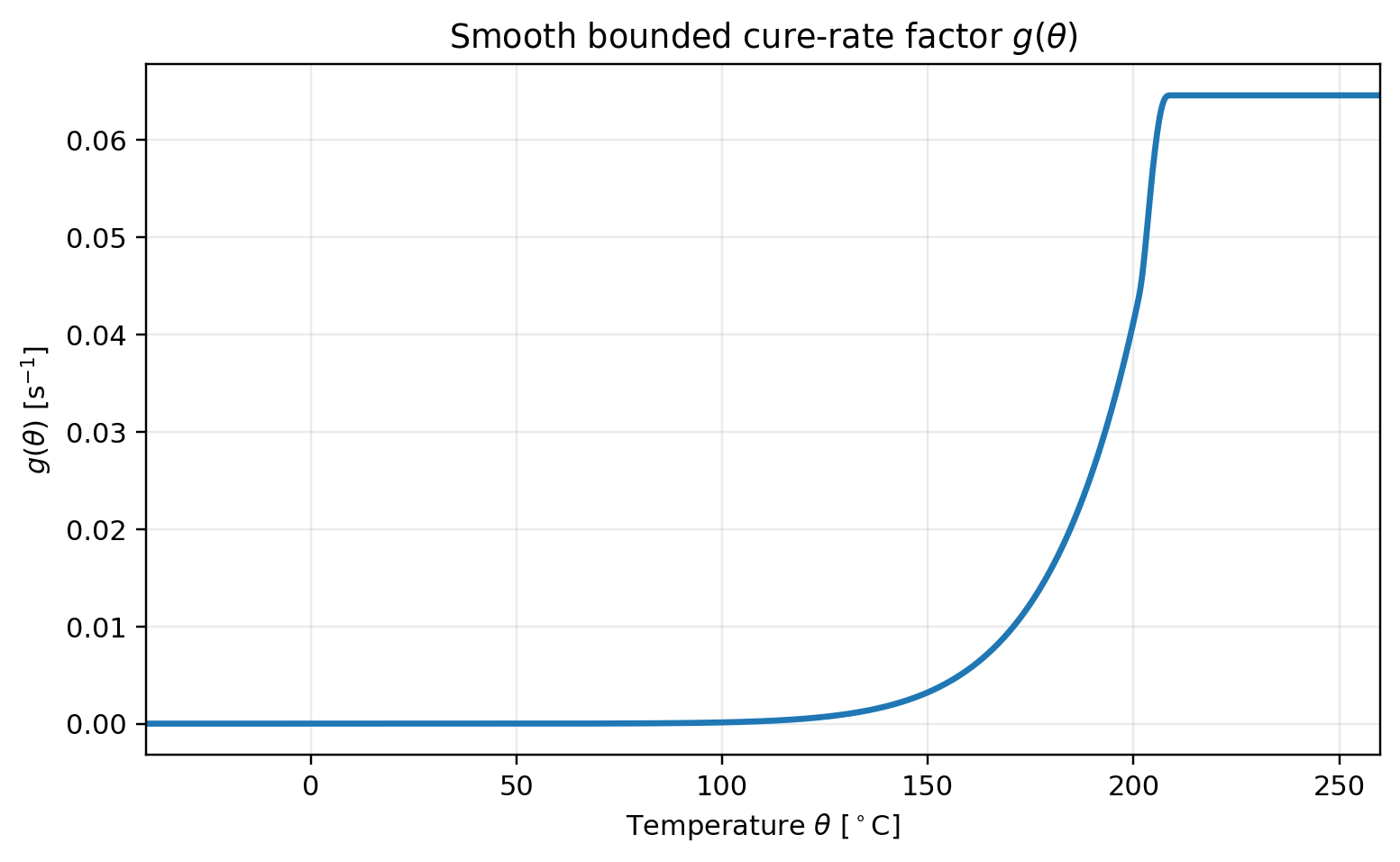}
  \caption{Globally bounded smooth temperature factor $g(\theta)$. It coincides with the Arrhenius law on $0\le\theta\le200\,{}^\circ\mathrm C$, is smoothly regularized on $[-10,0]$, and smoothly saturates to the constant value $g_A(210)$ on $[200,210]$.}
  \label{fig:g-temperature}
\end{figure}

For the cure rate we use
\begin{equation}
 f(\alpha,\theta)=g(\theta)\alpha^m(1-\alpha)^n,
 \label{eq:SB-rate}
\end{equation}
where, on the physically relevant temperature interval, $g$ agrees with the Arrhenius factor
\begin{equation}
 g_A(\theta)=A_0\exp\!\left(-\frac{E}{R(\theta+273.15)}\right),
 \qquad R=8.314\ \mathrm{J\,mol^{-1}K^{-1}},
 \label{eq:g-arrhenius}
\end{equation}
where $A_0>0$ is the pre-exponential factor, $E>0$ the activation energy, and $R$ the universal gas constant. 
Here $\theta$ is measured in degrees Celsius, so $\theta+273.15$ is the absolute temperature in kelvin. 
For the analytical results it is convenient to replace $g_A$ outside the physically relevant range by a globally bounded smooth extension. We use the classical smooth transition function
\begin{equation}
 \psi(r)=
 \begin{cases}
 0, & r\le 0,\\
 \exp(-1/r), & r>0,
 \end{cases}
 \qquad
 \chi(r)=\frac{\psi(r)}{\psi(r)+\psi(1-r)}.
 \label{eq:smooth-step}
\end{equation}
Then $\chi(r)=0$ for $r\le0$, $\chi(r)=1$ for $r\ge1$, and all derivatives of $\chi$ vanish at $r=0$ and $r=1$. With a transition width of $10\,{}^\circ\mathrm C$, define
\begin{equation}
 g(\theta)=
 \begin{cases}
 g_A(-10), & \theta\le -10,\\[1mm]
 \left(1-\chi\!\left(\frac{\theta+10}{10}\right)\right)g_A(-10)
 +\chi\!\left(\frac{\theta+10}{10}\right)g_A(\theta),
 & -10<\theta<0,\\[2mm]
 g_A(\theta), & 0\le\theta\le200,\\[1mm]
 \left(1-\chi\!\left(\frac{\theta-200}{10}\right)\right)g_A(\theta)
 +\chi\!\left(\frac{\theta-200}{10}\right)g_A(210),
 & 200<\theta<210,\\[2mm]
 g_A(210), & \theta\ge210.
 \end{cases}
 \label{eq:g-bounded}
\end{equation}
Consequently,
\[
 g\in C_b^\infty(\mathbb R),
\]
and $g$ agrees exactly with the Arrhenius law throughout $0\le\theta\le200\,{}^\circ\mathrm C$. The lower regularization removes the mathematical singularity of \eqref{eq:g-arrhenius} at $\theta=-273.15\,{}^\circ\mathrm C$, while the upper transition smoothly saturates the reaction factor to a constant. For the baseline values $A_0=10^8\,\mathrm{s^{-1}}$ and $E=85\,\mathrm{kJ\,mol^{-1}}$, the resulting function is shown in Figure~\ref{fig:g-temperature}.

The \v{S}est\'ak--Berggren law has been applied directly to SBR/BR compounds intended for tire applications; reported exponents vary appreciably with formulation and filler content \cite{SBRBR2023}. The values $m=0.5$ and $n=1$ are therefore used here as smooth baseline shape parameters. Likewise, $E=85\,\mathrm{kJ\,mol^{-1}}$ and $A_0=10^8\,\mathrm{s^{-1}}$ are intended as initial numerical values on the scale encountered in rubber-vulcanization kinetics, rather than as a fitted pair for a particular tire compound. In applications, $A_0,E,m,n$ should be identified simultaneously from rheometer or DSC data.

\subsection{Simulation of the state system}\label{subsec:state-simulation}
The optimization workflow uses automatic adjoint differentiation with \texttt{dolfinx-\allowbreak adjoint}, which generates the adjoint-based gradients, together with a Python-based optimization routine \texttt{scipy.\allowbreak optimize.\allowbreak minimize}.

The coupled heat--curing system is discretized in space by the finite element
method and in time by an incrementally decoupled scheme implemented in FEniCSx.
At each time level, the temperature is computed first by an implicit Euler
step, followed by an explicit Euler update of the cure variable. Thus, no
monolithic nonlinear system needs to be solved.

Let $0=t_0<t_1<\cdots<t_N=1$ partition the normalized time interval and
let $\Delta t_j=t_{j+1}-t_j$. Given the approximations $\theta_h^j$ and
$\alpha_h^j$, we first compute $\theta_h^{j+1}\in V_h$, where
$V_h\subset H^1(\Omega)$ is a conforming finite element space, from
\begin{align}
 &\frac{c}{\Delta t_j}(\theta_h^{j+1}-\theta_h^j,v_h)_{L^2(\Omega)}
 +\tau\bigl(k(\alpha_h^j)\nabla\theta_h^{j+1},
                 \nabla v_h\bigr)_{L^2(\Omega)}\nonumber\\
 &\quad+\tau\bigl(h(t_{j+1})(\theta_h^{j+1}-\theta_b),v_h\bigr)_{L^2(\Gamma_b)}
 +\tau\bigl(h_m(\theta_h^{j+1}-\theta_m),v_h\bigr)_{L^2(\Gamma_m)}\nonumber\\
 &\hspace{2cm}=\tau\ell\bigl(f(\alpha_h^j,\theta_h^j),v_h\bigr)_{L^2(\Omega)}
 \qquad\text{for all }v_h\in V_h.
 \label{eq:numerics-heat-step}
\end{align}
Here the conductivity and the reaction source are evaluated at the preceding
time level. Consequently, the temperature step is a linear elliptic problem.
The insulated boundary $\Gamma_N$ contributes no boundary integral.

With the newly computed temperature, the degree of cure is updated pointwise
by explicit Euler:
\begin{equation}\label{eq:numerics-cure-euler}
 \alpha_h^{j+1}=\alpha_h^j+\tau\Delta t_j
 f(\alpha_h^j,\theta_h^{j+1}).
\end{equation}
This update is local in space and requires no additional global linear solve.
The time increment must be sufficiently small to resolve the cure kinetics;
in particular, preservation of the physical bounds on $\alpha_h^j$ should be
checked in the experiments.

The values for initial data, boundary temperatures, control parameters, and
 discretization settings are listed in Table~\ref{tab:simulation-parameters}.
Physical material parameters are given separately in Section~\ref{subsec:model-data}.
\begin{table}[htbp]
\centering
\caption{System parameters.}
\label{tab:simulation-parameters}
\small
\begin{tabular}{p{0.43\textwidth}p{0.34\textwidth}l}
\hline
Quantity & Value & Unit \\
\hline
Initial temperature $\theta_0$ & 45 & $^\circ\mathrm C$ \\
Bladder temperature $\theta_b$ & 195 & $^\circ\mathrm C$ \\
Mold temperature $\theta_m$ & 170 & $^\circ\mathrm C$ \\
Mold heat transfer coefficient $h_m$ & 1000 & $\mathrm{W\,m^{-2}K^{-1}}$ \\
Boundary control $h(t)$ & 50 & $\mathrm{W\,m^{-2}K^{-1}}$ \\
Final physical time $\tau$ & 2400 & $\mathrm s$ \\
Number of nodes & 390 & -- \\
Time increment $\Delta t$ & 12 & $\mathrm s$ \\
\hline
\end{tabular}
\end{table}

\begin{figure}[p]
\centering
\includegraphics[width=0.78\textwidth]{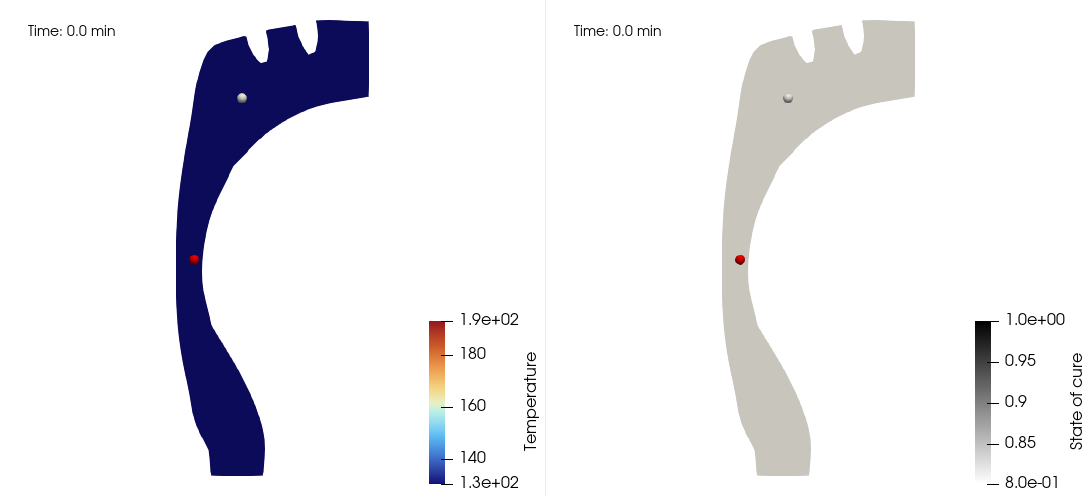}\par\vspace{0.3em}
\includegraphics[width=0.78\textwidth]{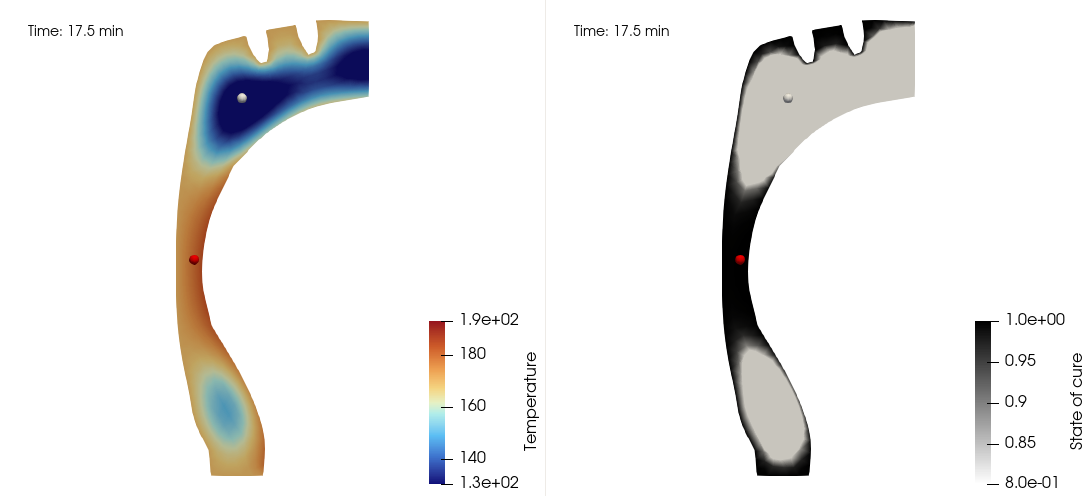}\par\vspace{0.3em}
\includegraphics[width=0.78\textwidth]{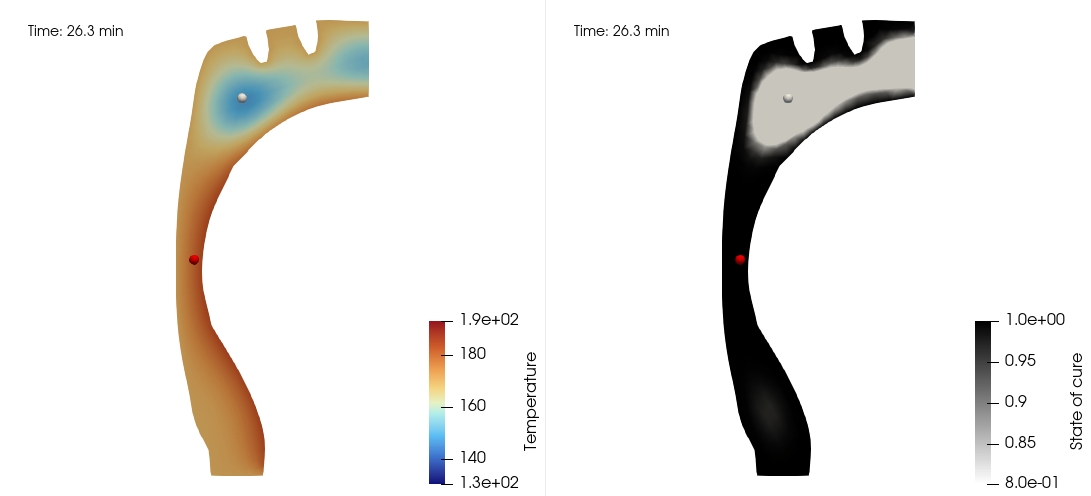}\par\vspace{0.3em}
\includegraphics[width=0.78\textwidth]{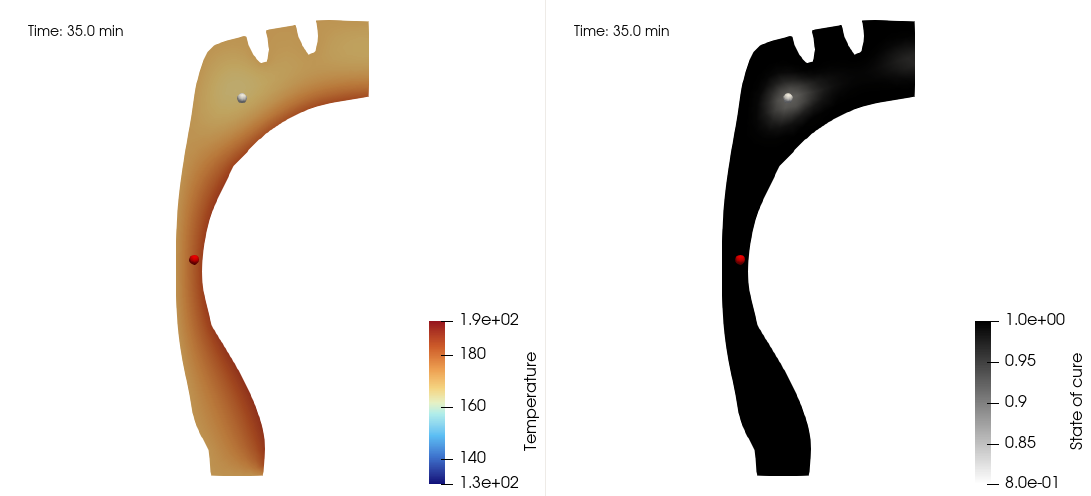}
\caption{Snapshots of a forward solve of the coupled state system. 
Temperature (left) and degree of cure (right) at increasing times from top to bottom;
the time is indicated in each panel. The red and white markers show the two points whose
trajectories are plotted in Figure~\ref{fig:forward-point-trajectories}.}
\label{fig:forward-state-snapshots}
\end{figure}

\begin{figure}[htbp]
\centering
\includegraphics[width=0.49\textwidth]{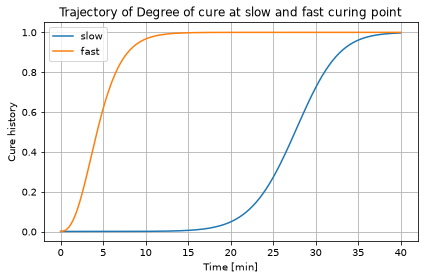}\hfill
\includegraphics[width=0.49\textwidth]{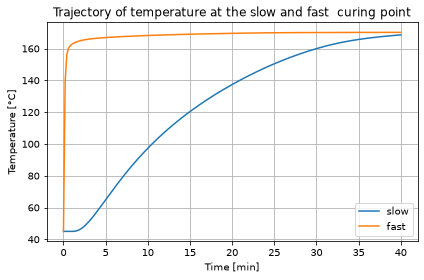}
\caption{
    Degree of cure and temperature at two selected points.
    Degree of cure (left) and temperature (right) at the points with early (orange) and
    delayed (blue) onset of vulcanization, marked red and white in
    Figure~\ref{fig:forward-state-snapshots}.
}
\label{fig:forward-point-trajectories}
\end{figure}

Figure~\ref{fig:forward-state-snapshots} illustrates the evolution of the
 temperature and the degree of cure during a forward simulation of the coupled
 state system. The nonuniform temperature distribution reflects the geometry
 of the tire cross-section: differences in local thickness and proximity to
 the heated boundaries lead to different heating rates. Since the curing
 kinetics depend strongly on temperature, these spatial variations also cause
 vulcanization to begin at different times in different parts of the domain.
 For further illustration, Figure~\ref{fig:forward-point-trajectories}
 compares the temporal evolution of temperature and degree of cure at two
 deliberately selected points, marked in the snapshots, representing an early
 and a delayed onset of vulcanization.

\begin{table}[htbp]
\centering
\caption{Parameters for the numerical time-optimal control problem.}
\label{tab:optimization-parameters}
\small
\begin{tabular}{p{0.55\textwidth}p{0.29\textwidth}}
\hline
Quantity & Value \\
\hline
Terminal curing weight $\mu_1$ & $10^9$ \\
Control regularization weight $\mu_2$ & $10^{-6}$ \\
Initial final-time guess $\tau^{(0)}$ & 1800 \\
Initial boundary-control guess $h^{(0)}(t)$ & 50 \\
\hline
\end{tabular}
\end{table}

\subsection{Numerical time-optimal control}\label{subsec:numerical-optimal-control}
We now consider the numerical solution of the time-optimal control problem
$(\mathsf P)$ defined in Section~\ref{subsec:time-transformation}. The bladder heat-transfer coefficient
$h$ and the final physical time $\tau$ are optimized simultaneously. On the
normalized time interval $(0,1)$, the state is computed with the discretization
introduced in Section~\ref{subsec:state-simulation}. In particular, the factor
$\tau$ in the state equations accounts for the variable process duration
without changing the computational time interval.

For the numerical optimization, the control is represented by its values at
control nodes in time, with a piecewise linear interpolation $h_{\Delta t}$.
Together with $\tau$, these values form the finite-dimensional optimization
variables. The pointwise bounds on $h$ and the prescribed interval for $\tau$
are imposed directly. We minimize the discretized reduced objective
\begin{equation}\label{eq:numerical-reduced-objective}
 j_{h,\Delta t}(h_{\Delta t},\tau)
 :=J\bigl(\theta_{h,\Delta t}(h_{\Delta t},\tau),
          \alpha_{h,\Delta t}(h_{\Delta t},\tau),
          h_{\Delta t},\tau\bigr),
\end{equation}
where $(\theta_{h,\Delta t},\alpha_{h,\Delta t})$ denotes the solution of
the discrete state system. The objective includes the terminal cure mismatch,
the $H^1$ regularization of the boundary
control, and the final time itself, as in~\eqref{eq:J}.

The coupled state system is discretized with the FEniCSx (DOLFINx)
finite element framework. Adjoint-based derivatives of the discrete reduced
objective are generated automatically using \texttt{dolfinx-\allowbreak adjoint}. The
resulting finite-dimensional problem is solved using the L-BFGS-B algorithm
provided by \texttt{scipy.\allowbreak optimize}. The iteration is terminated when the
relative change in the reduced cost functional satisfies
\begin{equation}\label{eq:bfgs-stopping}
 \frac{j_k-j_{k+1}}{\max\{1,|j_k|,|j_{k+1}|\}}\le 10^{-9},
\end{equation}
where $j_k$ denotes the reduced objective at iteration $k$. The numerical
results were found to be independent of the initial guesses for $\tau$ and
$h$ within the tested range. The weights in the cost functional and the
initial values used for the optimization are listed in
Table~\ref{tab:optimization-parameters}.

\begin{figure}[htb]
\centering
\includegraphics[width=\textwidth]{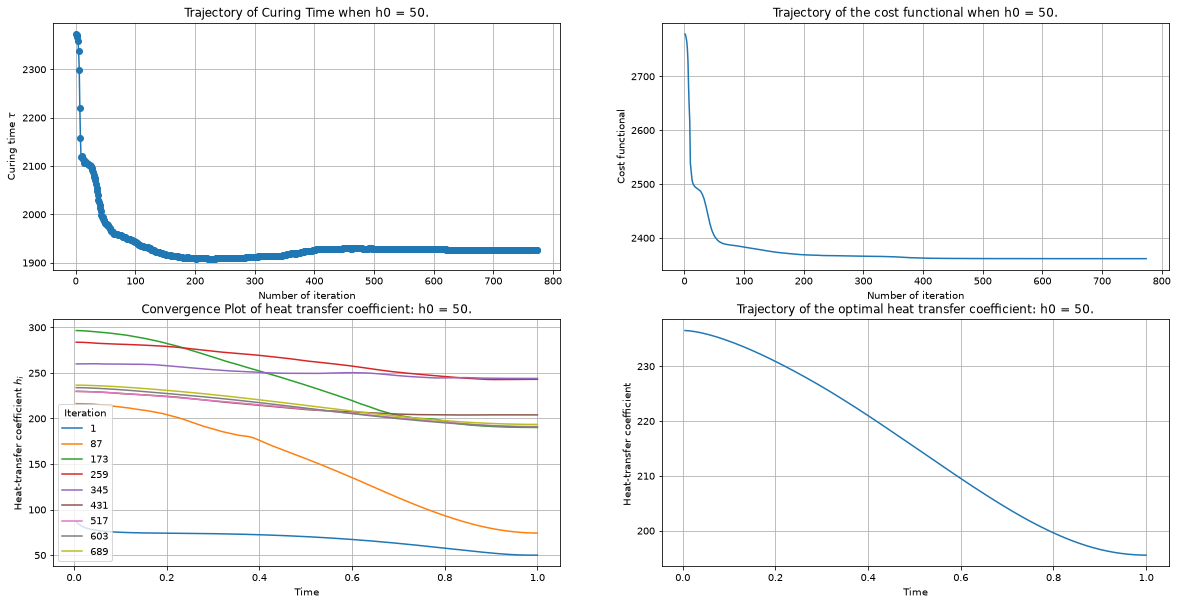}
\caption{Results of the numerical optimization for $h^{(0)}=50$.
Clockwise from the upper left: evolution of the curing time $\tau$,
evolution of the reduced cost functional, optimized heat-transfer
coefficient $\widetilde h$, and selected iterates of the heat-transfer
coefficient.}
\label{fig:optimization-convergence}
\end{figure}

\begin{figure}[p]
\centering
\includegraphics[width=0.96\textwidth]{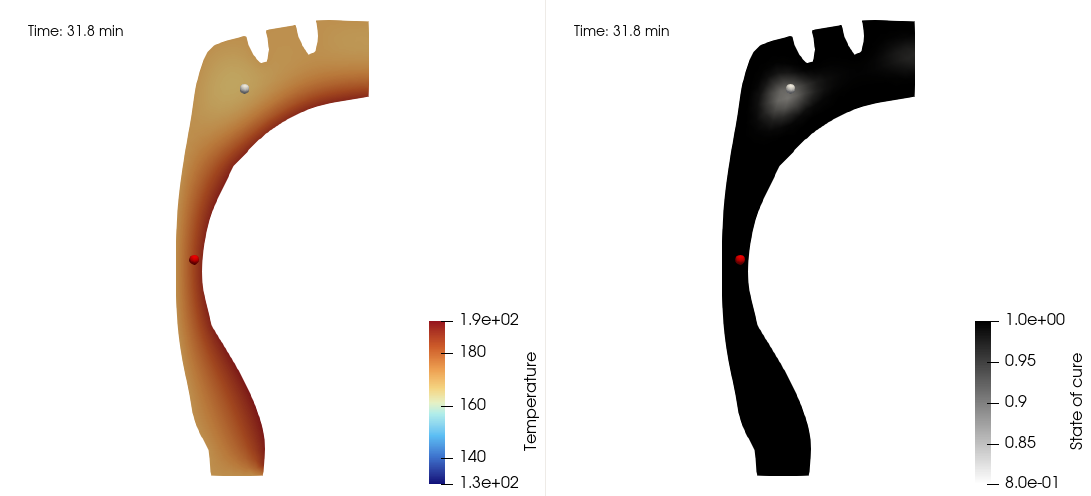}\par\vspace{0.8em}
\includegraphics[width=0.96\textwidth]{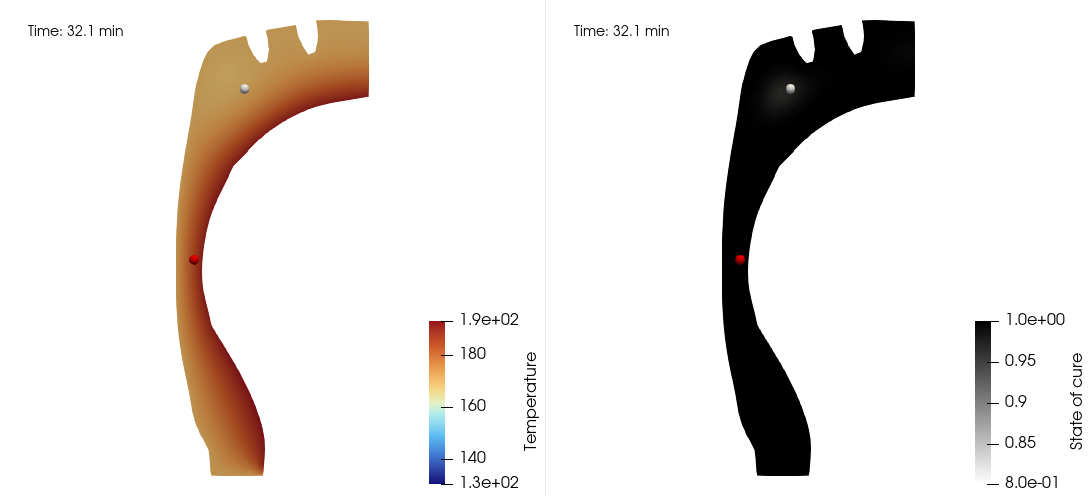}
\caption{Terminal states at the minimal and the optimized end time.
Temperature (left) and degree of cure (right) at the smallest end time reached during
the optimization (top, 31.8~min) and at the optimized end time (bottom, 32.1~min).}
\label{fig:minimal-optimal-endtime-distributions}
\end{figure}

Figure~\ref{fig:optimization-convergence} illustrates the evolution of the
optimization iterates for the initial control value $h^{(0)}=50$. The
curing time initially decreases considerably, while the reduced cost
functional decreases throughout the iteration. The final optimized curing
time is not the smallest curing time attained by the intermediate iterates.
This is consistent with the structure of the objective functional, which
balances process duration against terminal curing accuracy and control
regularization. In particular, shortening the process does not necessarily
improve the objective if the resulting degree of cure is insufficient.
Figure~\ref{fig:minimal-optimal-endtime-distributions} illustrates that curing is not complete at the
smallest curing time reached during the optimization.

\begin{figure}[p]
\centering
\includegraphics[width=0.49\textwidth]{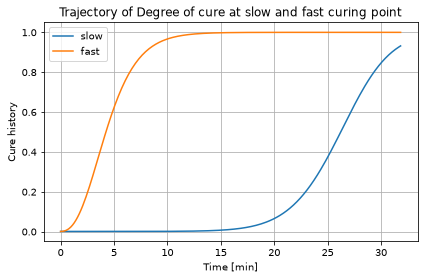}\hfill
\includegraphics[width=0.49\textwidth]{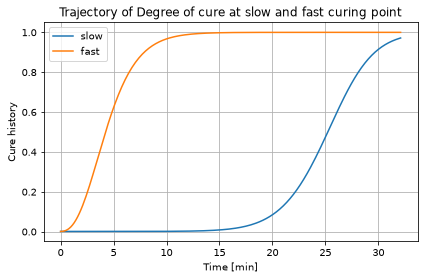}
\caption{Degree of cure at the selected points for the minimal and optimized end time.
Early (orange) and delayed (blue) onset of vulcanization, up to the smallest end time
reached during the optimization (left, 31.8~min) and up to the optimized end time
(right, 32.1~min).}
\label{fig:minimal-optimal-curing-trajectories}
\end{figure}

Figure~\ref{fig:minimal-optimal-endtime-distributions} compares the terminal
states at the smallest end time encountered during the optimization and at
the optimized end time. Although the shorter process already produces a
high degree of cure in much of the domain, curing remains incomplete in
the region with delayed onset of vulcanization. Figure~\ref{fig:minimal-optimal-curing-trajectories}
compares the time evolution of the degree of cure at the selected points,
with particular emphasis on the slowly curing point: the left panel is
truncated at the smallest end time encountered during optimization, while
the right panel extends to the optimal end time. In the left panel, the
degree of cure at the slowly curing point reaches only about $0.93$. By
contrast, the right panel shows that it attains a value of about $0.97$,
close to the target, only at the final optimized end time. Note that, by
Lemma~\ref{lem:ode}, complete cure $\alpha=1$ is never reached in finite
time. This illustrates why reducing the end time further
would leave the slowly curing region insufficiently vulcanized, and why
the terminal curing term in the objective counterbalances the preference
for a shorter process.

The choice of the weights in the objective functional is crucial for
balancing the competing objectives. In particular, the curing time and
the terminal degree-of-cure mismatch have different physical units and
numerical orders of magnitude. The weight $\mu_1$ must therefore be
scaled appropriately relative to the time term so that neither short
process duration nor adequate terminal curing dominates the optimization
solely because of its numerical magnitude. The control regularization
weight $\mu_2$ must be chosen consistently with this balance.

\section{Conclusions}
We have studied a time-optimal control problem for a coupled heat-transfer and
curing model of tire vulcanization, in which the heat-transfer coefficient at
the bladder boundary and the process end time are optimized. For the
rescaled state system, we established well-posedness and stability, proved
existence of an optimal control, and derived the linearized and adjoint
systems together with first-order necessary optimality conditions. Numerical
simulations illustrate the spatially nonuniform evolution of curing and the
trade-off between reducing the process duration and achieving the desired
terminal degree of cure. They also highlight the importance of appropriately
scaling the terms in the objective functional.

Several extensions are of interest. On the modeling side, the boundary
control could be linked to steam pressure through pressure-dependent
saturation temperature and heat-transfer laws, or augmented by steam dynamics.
Moreover, curing kinetics that account for overcuring and thermal reversion
would allow the model to describe deterioration due to prolonged heating.
On the optimization side, replacing or complementing the terminal tracking
penalty by pointwise-in-space inequality constraints on the terminal curing
quality would provide a more direct way to enforce sufficient curing while
avoiding excessive degradation. Such constraints present additional
analytical and numerical challenges, particularly when combined with
nonmonotone curing quality.

\section*{Computational tools}
The numerical implementation uses the Python programming language and the
FEniCSx finite element framework for discretization of the coupled heat and
curing equations. Adjoint-based gradients are generated automatically using
\texttt{dolfinx-\allowbreak adjoint}, and a Python-based optimization routine is used to
update the boundary heat-transfer control and the final curing time.

\section*{AI Declaration}
During the preparation of this manuscript, the authors used OpenAI ChatGPT
(including GPT-6) and Anthropic Claude (including Claude Opus 5.5) to assist with drafting and revising text, organizing
mathematical arguments, discussing proof strategies, checking formal
derivations, and preparing \LaTeX{} material. All mathematical statements,
proofs, references, and numerical results remain subject to independent
verification by the authors, who take full responsibility for the accuracy,
originality, and final content of the paper.
\section*{Acknowledgments}
We thank Solomon Negash and Fufa Leta of Horizon Addis Tyre Manufacturing PLC, Addis Ababa, Ethiopia, for introducing us to the tire curing problem during a visit to the company. 
Their input provided the starting point for the mathematical model and optimization study presented here. 
A.\,A.~Arara gratefully acknowledges the hospitality of the Weierstrass Institute for Applied Analysis and Stochastics (WIAS) during his research stays in Berlin.

\section*{Author contributions}
All authors contributed equally to this work, including the modeling,
mathematical analysis, numerical implementation, and writing of the
manuscript. Authors are listed in alphabetical order. All authors read and
approved the final manuscript.

\section*{Funding}
This work was partially supported by a grant from the IMU-CDC and the Simons
Foundation.

\section*{Data availability}
No datasets were analyzed in this study. All model and simulation parameters
are given in the article. The code used to generate the numerical results is
available from the corresponding author on reasonable request.

\section*{Declarations}
\subsection*{Competing interests}
The authors declare no competing interests.

\bibliographystyle{plainetal}
\bibliography{references}

\end{document}